\documentclass[11pt,a4paper]{article}

\usepackage[english]{babel}
\usepackage[utf8]{inputenc}
\usepackage[margin=2.6cm]{geometry}
\usepackage{amsmath,amsthm,amssymb}
\usepackage{graphicx}
\usepackage{microtype}
\usepackage{authblk}
\usepackage{xcolor}
\usepackage[colorlinks=true,linkcolor=blue!60!black,citecolor=green!40!black,urlcolor=blue!60!black]{hyperref}

\theoremstyle{plain}
\newtheorem{theorem}{Theorem}[section]
\newtheorem{proposition}[theorem]{Proposition}
\newtheorem{lemma}[theorem]{Lemma}
\newtheorem{corollary}[theorem]{Corollary}
\theoremstyle{definition}
\newtheorem{definition}[theorem]{Definition}
\theoremstyle{remark}
\newtheorem{remark}[theorem]{Remark}

\numberwithin{equation}{section}

\title{Formal concepts in random binary contexts:\\ asymptotic enumeration, concentration,\\
and higher-dimensional extensions}

\author[1]{Olivier Bodini}

\affil[1]{LAGA, Universit\'e Sorbonne Paris Nord, CNRS, UMR 7539, 99 av.\ J.-B.\ Cl\'ement, 93430 Villetaneuse, France\protect\\ \texttt{olivier.bodini@univ-paris13.fr}}

\date{}

\begin{document}

\maketitle

\begin{abstract}
We study the number $C$ of closed patterns, equivalently of formal concepts or of maximal
bicliques, of a random binary database with $n$ attributes and $m$ transactions, where $m$ is
polynomially related to $n$ and the entries are independent Bernoulli variables of parameter $p$.
We obtain a precise asymptotic enumeration: $\mathbb{E}(C)$ is quasi-polynomial, with
$\ln\mathbb{E}(C)=\frac{1}{\ln(1/p)}\left(\ln n\,\ln m-\ln m\,\ln\ln m-\ln n\,\ln\ln n\right)+O(\ln n)$,
and we determine $\mathbb{E}(C)$ up to a factor $1+o(1)$ as an explicit lattice sum, which shows that
$\ln\mathbb{E}(C)$ oscillates at the scale $\ln\ln n$. We show that almost all closed patterns have
$\log m-\log\log\log m+O(1)$ attributes and a support of size $\log n-\log\log\log n+O(1)$, where
$\log$ is the logarithm in base $1/p$, which proves a conjecture of Lhote, Rioult and Soulet, and
that $C$ is concentrated: $C/\mathbb{E}(C)\to1$ in $L^1$. Finally, for random $d$-dimensional binary
tensors with $d\ge3$, we show that almost all closed boxes ($d$-adic concepts) have exactly $d-2$
singleton components, so that their number reduces to the two-dimensional case, and is again
concentrated.
\end{abstract}



\section{Introduction}\label{sec:intro}

Frequent and closed patterns, and their enumeration, are central objects in data mining, where
they are used to generate association rules. Most papers that design new mining algorithms
assess their efficiency experimentally. Determining the number of closed sets of a given database
(equivalently, the size of its concept lattice) is $\sharp P$-complete~\cite{Kuznetsov01}, which
motivates an average-case analysis. Several papers~\cite{LhoteRS05,LhoteRS052,DavidLMR15,EmilionL09}
have studied random databases under various models.

In~\cite{LhoteRS05}, Lhote, Rioult and Soulet study the average number of frequent and closed
sets in a random database (see also~\cite{LhoteRS052}), and Section~5 of their paper lists open
problems. The first one asks for the average number of $\gamma$-closed patterns, that is, closed
patterns with a support of size at least $\gamma$, for a fixed threshold $\gamma$. The authors
conjecture that this number is asymptotically equivalent to the number of closed patterns whose
size is around $\log|\text{transactions}|$ and whose support has size around
$\log|\text{attributes}|$, with logarithms in base $1/p$. Note that~\cite{LhoteRS05} uses $m$ for
the number of attributes and $n$ for the number of transactions, which is the opposite of our
convention; in our notation, the conjecture predicts sizes around $x=\log m$ and supports around
$y=\log n$.

\paragraph{Related work.}
Emilion and L\'evy~\cite{EmilionL09} established exact formulas for the mean and the variance of
the size of the Galois lattice of an i.i.d.\ Bernoulli($p$) matrix, and similar formulas for the
number of closed frequent itemsets; the present paper is concerned with the asymptotic behaviour
of the mean as $n,m\to\infty$. Sakurai~\cite{Sakurai21} proved, in a related model of random formal
contexts, that the average number of formal concepts is superpolynomial for general
Bernoulli parameters $0<p,q<1$ (in the published version), without determining its precise order;
Yang et al.~\cite{YangTZW24} derived lower and upper bounds of superpolynomial form for the
expected number of formal concepts of a random context in which each attribute occurs with a
given probability.
For the analogous problem of maximal cliques in the Erd\H{o}s--R\'enyi graph $G(n,p)$, Sakurai and
Tokushige~\cite{SakuraiT22} determined the expected number up to a factor $n^{O(1)}$; our proof of
Theorem~\ref{thm:main} is similar in spirit. In both cases, the first moment is governed by a
balance between the number of candidate structures and a maximality factor. In the bipartite
setting, the two sides play different roles, the maximality condition acts in two directions, and
the joint integrality of the two sizes produces lattice effects (Corollary~\ref{cor:osc}); these
effects are of order $e^{O(\ln\ln n)}$, hence invisible at the precision $n^{O(1)}$. In dimension
$d\ge3$, closed boxes are the $d$-adic
concepts of polyadic concept analysis~\cite{Wille95,Voutsadakis02,BazinKN22}.

\paragraph{Our contributions.}
In graph-theoretic terms, we give a precise asymptotic enumeration of maximal bicliques in random
bipartite graphs, including a lattice correction that produces genuine oscillations in the
logarithm of the expectation. More precisely, let $C$ be the number of closed patterns of a random
$m\times n$ database with Bernoulli($p$) entries and $\ln m=\alpha\ln n+O(1)$, where $p$ and $\alpha$
are fixed, and let $L=\ln(1/p)$.
\begin{itemize}
\item We prove that $\mathbb{E}(C)$ is quasi-polynomial\footnote{Throughout, \emph{quasi-polynomial}
means $\exp\big(\Theta((\ln n)^2)\big)=n^{\Theta(\ln n)}$.} and determine $\ln\mathbb{E}(C)$ up to an
additive $O(\ln n)$ (Theorem~\ref{thm:main}), then up to an additive $O(\ln\ln n)$
(Theorem~\ref{thm:second}). Finally, we determine $\mathbb{E}(C)$ up to a factor $1+o(1)$, as an
explicit sum over a bounded number of lattice points (Theorem~\ref{thm:precise}); the resulting
expansion of $\ln\mathbb{E}(C)$ contains a term of order $\ln\ln n$ that oscillates with $n$, so that
no expansion of the form $c\ln\ln n+o(\ln\ln n)$ holds for the remainder of Theorem~\ref{thm:second}
(Corollary~\ref{cor:osc}).
\item We show that, on average, almost all closed patterns, and almost all $\gamma$-closed patterns
for a fixed $\gamma$, have $\log m-\log\log\log m+O(1)$ attributes and a support of size
$\log n-\log\log\log n+O(1)$ (Corollary~\ref{cor:lhote}). This proves the first open problem
of~\cite{LhoteRS05}, in a refined form.
\item We prove that $C$ is concentrated around its mean: $C/\mathbb{E}(C)\to1$ in $L^1$, and the
proportion of closed patterns with sizes in the above window tends to $1$ in probability
(Theorem~\ref{thm:conc}).
\item For the interpolation, via the Gamma function, of the expected number $\kappa(n,m,x,y,p)$ of
closed patterns of size $x$ with support of size $y$, we prove that the global maximizer is unique
and located at
$\log m-\log\log\log m+o(1)$ and $\log n-\log\log\log n+o(1)$ (Theorem~\ref{thm:global} and
Lemma~\ref{lem:max}); over integer sizes, the maximizer lies at distance $O(1)$ from this point
(Corollary~\ref{cor:discrete}).
\item For random $d$-dimensional tensors with $d\ge3$, we show that the expected number of closed
boxes is asymptotically a sum of two-dimensional contributions (Theorem~\ref{thm:dim}), and that
almost all closed boxes have exactly two non-trivial components (Corollary~\ref{cor:dimloc});
their number is also concentrated around its mean (Theorem~\ref{thm:concd}).
\end{itemize}

\begin{figure}[t]
\centering
\includegraphics[width=\textwidth]{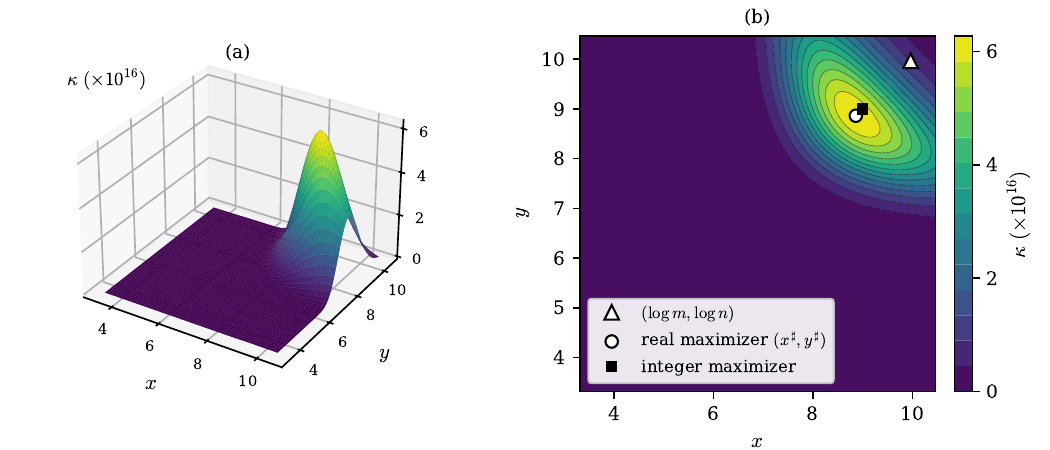}
\caption{\label{fig:courbe}Average number $\kappa(n,m,x,y,p)$ of closed patterns with $x$
attributes and a support of size $y$, interpolated to real $x,y$ via the Gamma function, for
$n=m=1000$, $p=1/2$ and $x,y\in[\log\log1000,\log1000+0.5]$, where $\log=\log_2$, so that
$\log\log1000\approx3.32$ and $\log1000\approx9.97$. (a)~Surface. (b)~Level sets, with the point
$(\log m,\log n)$ (triangle), the real maximizer $(x^\sharp,y^\sharp)\approx(8.86,8.86)$ (disc) and
the integer maximizer $(9,9)$ (square).}
\end{figure}

Figure~\ref{fig:courbe} illustrates the location of the maximum for moderate values of $n$ and $m$.
For $n=m=1000$ and $p=1/2$, the maximum of the Gamma interpolation of $\kappa$ is located at
$x=y\approx8.86$, before the point $(\log m,\log n)\approx(9.97,9.97)$, and the maximum over integer
sizes is at $x=y=9$. For such small values of $n$ and $m$, the direction of the shift depends on
$p$: for $n=m=1000$ and $p=0.1$ (not shown), the maximum is located at $x=y\approx3.15$, slightly
after $\log_{10}1000=3$. The sign of the shift is consistent with the term $-\log\log\log m$ of
Theorem~\ref{thm:global}, which is negative for $p=1/2$ ($\log_2\log_2\log_21000\approx1.73$) and
positive for $p=0.1$ ($\log_{10}\log_{10}\log_{10}1000\approx-0.32$). Throughout the paper,
numerical computations only illustrate the results; none of the proofs relies on
them.\footnote{A Maple sheet containing the details of some computations is available at
\url{http://lipn.fr/~david/ArticleDoc/closedSets.nw}.}

\paragraph{Organisation.}
Section~\ref{sec:model} describes the model. Section~\ref{sec:order} gives the exact formula for
$\mathbb{E}(C)$ and its order of magnitude. Section~\ref{sec:global} locates the maximum of the
Gamma interpolation of $\kappa$. Section~\ref{sec:second} gives the second-order expansion,
locates the closed patterns that dominate on average, and proves the concentration of $C$. Section~\ref{sec:dim} deals with higher
dimensions, including concentration, and Section~\ref{sec:conclusion} discusses open questions.

\section{Model and notation}\label{sec:model}

We recall the model of~\cite{LhoteRS05}. Let $\mathcal{A}$ be a set of $n$ attributes and
$\mathcal{T}$ a set of $m$ transactions. A database is represented by a binary $m\times n$ matrix
whose rows correspond to transactions and whose columns correspond to attributes; we write
$\chi_{i,j}\in\{0,1\}$ for the entry associated with the attribute $i\in\mathcal{A}$ and the
transaction $j\in\mathcal{T}$. The support of an attribute $i$ is the set
$\{j\in\mathcal{T} : \chi_{i,j}=1\}$ of transactions in which it appears, and the support of a set
of attributes is the intersection of the supports of its elements.

\begin{definition}
A pattern $(X,Y)$, with $X\subseteq\mathcal{A}$ and $Y\subseteq\mathcal{T}$, is \emph{closed} if
\begin{itemize}
\item for all $i\in X$ and all $j\in Y$, $\chi_{i,j}=1$;
\item for all $i\in \mathcal{A}\setminus X$, there exists $j\in Y$ such that $\chi_{i,j}=0$
($X$ is maximal by inclusion for its support $Y$);
\item for all $j\in \mathcal{T}\setminus Y$, there exists $i\in X$ such that $\chi_{i,j}=0$
($Y$ is maximal by inclusion for its associated set $X$).
\end{itemize}
\end{definition}

A pattern $(X,Y)$ is closed if and only if $(Y,X)$ is a formal concept, in the sense of formal
concept analysis~\cite{GanterW99}, of the context with object set $\mathcal{T}$, attribute set
$\mathcal{A}$ and incidence relation $\{(j,i) : \chi_{i,j}=1\}$. Equivalently, a closed pattern
is a maximal rectangle full of $1$s in the matrix (up to a permutation of the rows and columns),
that is, a maximal biclique of the associated bipartite graph. The map $(X,Y)\mapsto X$ is a
bijection between closed patterns and closed sets of attributes (the intents)~\cite{GanterW99}, so
counting one or the other is equivalent.

The entries of the matrix are independent random variables with the Bernoulli distribution of
parameter $p\in\,]0,1[$. We assume that $n$ and $m$ are polynomially related: $m=m(n)$ is an
integer such that $\ln m=\alpha\ln n+O(1)$ for a fixed $\alpha>0$ (for instance
$m=\lfloor n^\alpha\rfloor$), and we let $n\to\infty$. All the statements below are expressed in
terms of the actual dimensions $n$ and $m$.

\paragraph{Notation.} Throughout, $\ln$ is the natural logarithm, $\log=\log_{1/p}$ is the
logarithm in base $1/p$, and $L=\ln(1/p)$, so that $\log t=\ln t/L$. We denote by $C$ the number of
closed patterns.

\section{Exact formula and order of magnitude}\label{sec:order}

Let $(X,Y)$ be a pattern with $x=|X|$ and $y=|Y|$. There are $\binom{n}{x}\binom{m}{y}$ choices
for $(X,Y)$, and the probability that $X\times Y$ is a rectangle of $1$s is $p^{xy}$. The
probability that each of the $n-x$ other attributes has at least one $0$ on $Y$ is
$(1-p^y)^{n-x}$, and the probability that each of the $m-y$ other transactions has at least one
$0$ on $X$ is $(1-p^x)^{m-y}$. Since these three events depend on the disjoint sets of entries
$X\times Y$, $(\mathcal{A}\setminus X)\times Y$ and $X\times(\mathcal{T}\setminus Y)$, they are
independent. By linearity of expectation,
\begin{equation}\label{eq:EC}
\mathbb{E}(C)=\sum_{x=1}^{n}\sum_{y=1}^{m}\kappa(n,m,x,y,p)+\delta,
\qquad
\kappa(n,m,x,y,p)=\binom{n}{x}\binom{m}{y}p^{xy}\left(1-p^{y}\right)^{n-x}\left(1-p^{x}\right)^{m-y},
\end{equation}
where $\delta=(1-p^m)^n+(1-p^n)^m\in[0,2]$ accounts for the two possible closed patterns with
$X=\emptyset$ or $Y=\emptyset$; it is negligible in what follows. This formula was already
obtained by Emilion and L\'evy~\cite{EmilionL09}; see also~\cite[Proposition~4.1]{Sakurai21} for an
exact formula in a related model. Note that the closedness events of different patterns are far
from independent, since closed patterns form a lattice; this does not matter here, as
\eqref{eq:EC} only relies on linearity of expectation.

\subsection{Notation and elementary facts}

Let $N=\ln n$, $M=\ln m=\alpha N+O(1)$, $x_0=M/L=\log m$, $y_0=N/L=\log n$, and $h(t)=t\ln t-t$. We set
\begin{align*}
\Phi(n,m)&=\frac{1}{L}\Big(\ln n\,\ln m-\ln m\,\ln\ln m-\ln n\,\ln\ln n\Big),\\
\Phi'(n,m)&=\frac{1}{L}\big(MN-M\ln x_0-N\ln y_0\big)=\frac{MN}{L}-x_0\ln x_0-y_0\ln y_0 .
\end{align*}
Since $\ln x_0=\ln M-\ln L$ and $\ln y_0=\ln N-\ln L$, we have $\Phi'-\Phi=(M+N)\ln L/L=O(\ln n)$.
All constants in the $O(\cdot)$ below depend only on $p$ and $\alpha$, and all inequalities are
claimed for $n\ge n_0(p,\alpha)$ large enough; in particular we assume $e\le x_0\le n/2$,
$e\le y_0\le m/2$, $M>1+\ln y_0$ and $N>1+\ln x_0$. For a pattern size $(x,y)$, let
$$u=N-yL,\qquad v=M-xL,\qquad\text{so that}\qquad n\,p^{y}=e^{u},\quad m\,p^{x}=e^{v}.$$
We use the following facts.
\begin{itemize}
\item[(F1)] For integers $1\le k\le r$: $(r/k)^k\le\binom{r}{k}\le(er/k)^k$, i.e.\
$k\ln r-k\ln k\le\ln\binom{r}{k}\le k\ln r-h(k)$.
\item[(F2)] $1-t\le e^{-t}$ for $t\in[0,1]$, and $1-t\ge e^{-2t}$ for $t\in[0,1/2]$.
\item[(F3)] By convexity of $t\mapsto t\ln t$: $t\ln t\ge t_0\ln t_0+(1+\ln t_0)(t-t_0)$ for all
$t,t_0>0$. Moreover, $h$ is increasing on $[1,+\infty[$.
\item[(F4)] $xN+yM-xyL=\dfrac{MN-uv}{L}$ (direct expansion of $uv$).
\item[(F5)] Writing $b_{r,q}(k)=\binom{r}{k}q^k(1-q)^{r-k}\in[0,1]$ for the binomial probabilities,
$$\kappa(n,m,x,y,p)=\binom{m}{y}\,b_{n,p^{y}}(x)\,(1-p^{x})^{m-y}=\binom{n}{x}\,b_{m,p^{x}}(y)\,(1-p^{y})^{n-x}.$$
Indeed, the set of attributes common to $y$ given transactions has a binomial size
$\mathrm{Bin}(n,p^y)$. Moreover, by (F1), $b_{n,p^y}(x)\le\binom{n}{x}p^{xy}\le(e\,n\,p^y/x)^x
=\exp\big(x(1+u-\ln x)\big)$, and symmetrically $b_{m,p^x}(y)\le\exp\big(y(1+v-\ln y)\big)$.
\end{itemize}

\subsection{Lower and upper bounds}

\begin{proposition}[Lower bound]\label{prop:lower}
Let $\bar x=\lceil x_0\rceil$ and $\bar y=\lceil y_0\rceil$. Then
$\ln\kappa(n,m,\bar x,\bar y,p)\ge\Phi'(n,m)-O(\ln\ln n)$. Consequently,
$\ln\mathbb{E}(C)\ge\Phi(n,m)-O(\ln n)$.
\end{proposition}

\begin{proof}
Since $\bar x\ge x_0$, we have $m\,p^{\bar x}\le1$, hence $p^{\bar x}\le 1/m\le1/2$ and, by (F2),
$(1-p^{\bar x})^{m-\bar y}\ge\exp(-2m\,p^{\bar x})\ge e^{-2}$; likewise
$(1-p^{\bar y})^{n-\bar x}\ge e^{-2}$. By (F1),
$\ln\binom{n}{\bar x}\binom{m}{\bar y}\ge\bar xN+\bar yM-\bar x\ln\bar x-\bar y\ln\bar y$.
With $\bar u=N-\bar yL$ and $\bar v=M-\bar xL$, both in $]-L,0]$, (F4) gives
$\bar xN+\bar yM-\bar x\bar yL=(MN-\bar u\bar v)/L\ge MN/L-L$. Finally,
$\bar x\ln\bar x\le(x_0+1)\ln(x_0+1)\le x_0\ln x_0+1+\ln(x_0+1)$, using
$\ln(x_0+1)\le\ln x_0+1/x_0$, and similarly for $\bar y$. Altogether,
$$\ln\kappa(n,m,\bar x,\bar y,p)\ge\frac{MN}{L}-x_0\ln x_0-y_0\ln y_0-\ln(x_0+1)-\ln(y_0+1)-L-6,$$
which is $\Phi'-O(\ln\ln n)$. The second claim follows from $\mathbb{E}(C)\ge\kappa(n,m,\bar x,\bar y,p)$
and $\Phi'=\Phi+O(\ln n)$.
\end{proof}

\begin{proposition}[Upper bound for every term]\label{prop:upper}
For all integers $1\le x\le n$ and $1\le y\le m$,
$$\ln\kappa(n,m,x,y,p)\le\Phi'(n,m)+O(\ln n).$$
\end{proposition}

\begin{proof}
Let $A_x=(1+\ln x_0)/L$ and $A_y=(1+\ln y_0)/L$; both are positive and $O(\ln\ln n)$.
By (F3) applied at $t_0=x_0$, with $x-x_0=-v/L$, for every $x\le x_0$ we get
\begin{equation}\label{eq:tangent}
-h(x)\le -x_0\ln x_0+x_0+A_x\,v,
\end{equation}
and similarly $-h(y)\le -y_0\ln y_0+y_0+A_y\,u$ for every $y\le y_0$.
We distinguish four cases, according to the signs of $u$ and $v$.

\emph{Case 1: $x\ge x_0$ and $y\ge y_0$ (i.e.\ $u,v\le0$).} Bounding the last two factors of
$\kappa$ by $1$ and using (F1) and (F4),
$\ln\kappa\le xN+yM-xyL-h(x)-h(y)=(MN-uv)/L-h(x)-h(y)$. Here $uv\ge0$, and since $h$ is increasing
on $[1,+\infty[$, $h(x)\ge h(x_0)$ and $h(y)\ge h(y_0)$. Hence $\ln\kappa\le\Phi'+x_0+y_0$.

\emph{Case 2: $x\le x_0$ and $y\le y_0$ (i.e.\ $u,v\ge0$).} As $x\le x_0\le n/2$, we have
$(n-x)p^y\ge e^{u}/2$, so (F2) gives $(1-p^y)^{n-x}\le\exp(-e^{u}/2)$; likewise
$(1-p^x)^{m-y}\le\exp(-e^{v}/2)$. With (F1), (F4) and $uv\ge0$,
$\ln\kappa\le MN/L-h(x)-h(y)-(e^u+e^v)/2$. By~\eqref{eq:tangent} and its analogue for $y$,
$$\ln\kappa\le\Phi'+x_0+y_0+\big(A_xv-e^{v}/2\big)+\big(A_yu-e^{u}/2\big).$$
Since $\sup_{s\in\mathbb{R}}(As-e^s/2)=A\ln(2A)-A$ for $A>0$, the last two brackets are
$O(\ln\ln n\,\ln\ln\ln n)$, and $\ln\kappa\le\Phi'+O(\ln n)$.

\emph{Case 3: $x\ge x_0$ and $y\le y_0$ (i.e.\ $u\ge0\ge v$).} By (F5),
$\kappa\le\binom{m}{y}\min\big(1,\exp(x(1+u-\ln x))\big)$. By (F1), $yL=N-u$ and the analogue
of~\eqref{eq:tangent} for $y$,
\begin{equation}\label{eq:Cmy}
\ln\binom{m}{y}\le yM-h(y)=\frac{MN}{L}-\frac{uM}{L}-h(y)
\le\frac{MN}{L}-y_0\ln y_0+y_0-\frac{u}{L}\big(M-1-\ln y_0\big).
\end{equation}
If $u\ge\ln x_0$, we bound the minimum by $1$; since $M-1-\ln y_0>0$ and
$(M/L)\ln x_0=x_0\ln x_0$, \eqref{eq:Cmy} gives
$\ln\kappa\le\Phi'+y_0+(\ln x_0)(1+\ln y_0)/L$.
If $0\le u<\ln x_0$, then $x\ge x_0>e^{u}$; the function $g(t)=t(1+u-\ln t)$ is decreasing
on $[e^u,+\infty[$, so $g(x)\le g(x_0)=x_0+uM/L-x_0\ln x_0$. Combining with the first
inequality of~\eqref{eq:Cmy} and with $-h(y)\le-y_0\ln y_0+y_0+A_yu$,
$$\ln\kappa\le\frac{MN}{L}-x_0\ln x_0-y_0\ln y_0+x_0+y_0+A_y\ln x_0 .$$
In both sub-cases, $\ln\kappa\le\Phi'+O(\ln n)$.

\emph{Case 4: $x\le x_0$ and $y\ge y_0$.} This is Case~3 with the roles of
$(n,x,u,x_0)$ and $(m,y,v,y_0)$ exchanged, using the second factorization in (F5); the quantity
$\Phi'$ is symmetric under this exchange.
\end{proof}

\begin{theorem}\label{thm:main}
With $\ln m=\alpha\ln n+O(1)$ and $p\in\,]0,1[$ fixed,
$$\ln\mathbb{E}(C)=\Phi(n,m)+O(\ln n)=\frac{1}{L}\Big(\ln n\,\ln m-\ln m\,\ln\ln m-\ln n\,\ln\ln n\Big)+O(\ln n),$$
that is,
$$\mathbb{E}(C)=n^{\log m}\,(\ln m)^{-\log m}\,(\ln n)^{-\log n}\,n^{O(1)}.$$
In particular, the average number of closed sets is quasi-polynomial, and for $m=n$,
$$\mathbb{E}(C)=n^{\log n}(\ln n)^{-2\log n}\,n^{O(1)}.$$
\end{theorem}

\begin{proof}
The lower bound is Proposition~\ref{prop:lower}. For the upper bound, by~\eqref{eq:EC} and
Proposition~\ref{prop:upper},
$\mathbb{E}(C)\le 2+nm\max_{x,y}\kappa(n,m,x,y,p)\le 2+\exp\big(\Phi'+O(\ln n)+(1+\alpha)\ln n\big)$,
and $\Phi'=\Phi+O(\ln n)$.
\end{proof}

This proof uses neither Theorem~\ref{thm:global} nor Lemma~\ref{lem:max} below. The lower bound
refines the superpolynomial lower bound obtained by Sakurai~\cite{Sakurai21} in a related model
(the published version covers general Bernoulli parameters $0<p,q<1$), and the proof of the upper
bound is similar in spirit to the one given by Sakurai and Tokushige~\cite{SakuraiT22} for maximal
cliques of $G(n,p)$. Yang et al.~\cite{YangTZW24} give upper and lower bounds of superpolynomial
form for the expected number of formal concepts; Theorem~\ref{thm:main} determines the logarithm
of this expectation, in the model considered here, up to an additive $O(\ln n)$.

\begin{remark}
The formula is symmetric in $n$ and $m$ (note that $n^{\log m}=m^{\log n}$), as it must be:
transposing the matrix maps closed patterns bijectively onto closed patterns.
Theorem~\ref{thm:second} below improves the error term to $O(\ln\ln n)$, with two more explicit
terms.
\end{remark}

\section{Location of the maximum}\label{sec:global}

In this section, $F(x,y)=\ln\kappa(n,m,x,y,p)$ denotes the Gamma interpolation of $\ln\kappa$ to
real $(x,y)\in D=[1,n]\times[1,m]$, where $\binom{r}{t}$ stands for
$\Gamma(r+1)/(\Gamma(t+1)\Gamma(r-t+1))$. The real maximizer of $F$ is an auxiliary analytic
object, without direct probabilistic meaning: only integer sizes contribute to $C$, and the integer
maximizer of $\kappa$ is described in Corollary~\ref{cor:discrete}. The interest of $F$ is that its
maximizer can be located very precisely, and that the proof provides the estimates used in
Section~\ref{sec:second}. We keep the notation of the previous section and set
$$\ell_x=\ln x_0,\quad \ell_y=\ln y_0,\quad \ell=\max(\ell_x,\ell_y),\quad
\beta_x=\log x_0=\frac{\ell_x}{L},\quad \beta_y=\log y_0=\frac{\ell_y}{L},$$
$$G_0=\frac{MN}{L}-h(x_0)-h(y_0),\qquad
\Sigma=(\beta_x\ln\beta_x-\beta_x)+(\beta_y\ln\beta_y-\beta_y).$$
Note that $\ell_x,\ell_y=\ln\ln n+O(1)$ and $\Sigma/\ell\to+\infty$. Let $\tau=4L+2$ and
$$Q=\big\{(x,y) : |v-\ln\beta_x|\le\tau,\ |u-\ln\beta_y|\le\tau\big\},$$
where, as before, $u=N-yL$ and $v=M-xL$. Since $u$ and $v$ are affine functions of $y$ and $x$,
$Q$ is a rectangle; for $n$ large, it lies in the interior of $D$ and $u,v>0$ on $Q$.

\begin{theorem}\label{thm:global}
For $n$ large enough, $F$ has a unique global maximizer $(x^\sharp,y^\sharp)$ on $D$. It is the
unique critical point of $F$ in $Q$, and
$$x^\sharp=\log m-\log\log\log m+O(1),\qquad y^\sharp=\log n-\log\log\log n+O(1).$$
\end{theorem}

Lemma~\ref{lem:max} below refines the $O(1)$ terms into $o(1)$ for this real maximizer, and
Corollary~\ref{cor:discrete} deals with integer sizes. Together, these results confirm the
first-order prediction of the conjecture of~\cite{LhoteRS05} for the location of the maximum, and
refine it.

\paragraph{Strategy of the proof.} Step~1 exhibits a point where $F\ge T:=G_0+\Sigma-2\ell$.
Step~2 shows that $F<T$ outside the rectangle $Q$, by a case analysis on the signs of $u$ and $v$
similar to the proof of Proposition~\ref{prop:upper}, but with the real-variable bounds (R1)--(R4)
below. Step~3 shows that $F$ is strictly concave on $Q$, which gives the uniqueness of the
maximizer and of the critical point.

\subsection{Facts on the Gamma function}

\begin{itemize}
\item[(G1)] $\ln\Gamma$ is strictly convex on $]0,+\infty[$ (Bohr--Mollerup), so $\psi=(\ln\Gamma)'$
is increasing and $\psi'>0$. Since $\ln\Gamma(s+1)-\ln\Gamma(s)=\ln s$, convexity gives
$\ln(s-1)\le\psi(s)\le\ln s$ for $s>1$.
\item[(G2)] Stirling's bounds~\cite[(5.6.1)]{OlverLBC10}: for $t>0$,
$h(t)+\frac12\ln(2\pi t)\le\ln\Gamma(t+1)\le h(t)+\frac12\ln(2\pi t)+\frac{1}{12t}$.
\end{itemize}
They imply the following real-variable versions of (F1).
\begin{itemize}
\item[(R1)] For real $t\in[1,r]$: $\ln\binom{r}{t}\le t\ln r-h(t)+1$. Indeed, by convexity,
$\ln\Gamma(r+1)-\ln\Gamma(r+1-t)\le t\,\psi(r+1)\le t\ln(r+1)\le t\ln r+1$, and
$\ln\Gamma(t+1)\ge h(t)$ by (G2), as $2\pi t\ge1$.
\item[(R2)] For real $t\in[1,\sqrt r]$ and $r$ large: $\ln\binom{r}{t}\ge t\ln r-h(t)-\frac12\ln(2\pi t)-3$.
Indeed, $\ln\Gamma(r+1)-\ln\Gamma(r+1-t)\ge t\,\psi(r+1-t)\ge t\ln(r-t)\ge t\ln r-2t^2/r$, and
we use the upper bound in (G2).
\item[(R3)] For $q\in\,]0,1[$ and real $t\in[1,r-1]$:
$\ln\binom{r}{t}+t\ln q+(r-t)\ln(1-q)\le 1$. Indeed, (G2) applied to $\Gamma(r+1)$,
$\Gamma(t+1)$ and $\Gamma(r-t+1)$, together with $t(r-t)\ge r/2$, gives
$\ln\binom{r}{t}\le rH(t/r)+1$ with $H(s)=-s\ln s-(1-s)\ln(1-s)$, and
$rH(t/r)+t\ln q+(r-t)\ln(1-q)=-r\,\mathrm{KL}(t/r\,\|\,q)\le0$, where $\mathrm{KL}$ is the
Kullback--Leibler divergence.
\item[(R4)] For real $t\in[r-1,r]$: $\ln\binom{r}{t}\le\ln r+1$, since $\Gamma(t+1)\ge\Gamma(r)$ and
$\Gamma\ge0.88$ on $]0,+\infty[$.
\end{itemize}
Finally, for $x\le x_0$ we have $0\le h(x_0)-h(x)=\int_x^{x_0}\ln t\,dt\le(x_0-x)\ell_x=\beta_xv$,
and for $x\ge x_0$ we have $h(x)-h(x_0)\ge(x-x_0)\ell_x\ge0$; similarly for $y$, with
$\beta_y u$ and $\ell_y$. We refer to these inequalities as (H).

\subsection{Proof of Theorem~\ref{thm:global}}

\emph{Step 1: a lower bound for $\max_D F$.} Let $\hat x=x_0-(\ln\beta_x)/L$ and
$\hat y=y_0-(\ln\beta_y)/L$, i.e.\ $\hat v=\ln\beta_x$ and $\hat u=\ln\beta_y$. By (R2) and (F4),
$\ln\binom{n}{\hat x}+\ln\binom{m}{\hat y}-\hat x\hat yL\ge(MN-\hat u\hat v)/L-h(\hat x)-h(\hat y)
-\frac12\ln(2\pi\hat x)-\frac12\ln(2\pi\hat y)-6$. Since $\ln\hat x\ge\ell_x-1$,
$h(x_0)-h(\hat x)=\int_{\hat x}^{x_0}\ln t\,dt\ge(\hat v/L)(\ell_x-1)=\beta_x\hat v-\hat v/L$, and
similarly for $\hat y$. Since $p^{\hat y}=e^{\hat u}/n\le1/2$ and $\ln(1-t)\ge-t-t^2$ on
$[0,1/2]$, $(n-\hat x)\ln(1-p^{\hat y})\ge-e^{\hat u}-e^{2\hat u}/n\ge-\beta_y-1$, and similarly
$(m-\hat y)\ln(1-p^{\hat x})\ge-\beta_x-1$. As $\beta_x\hat v-\beta_x=\beta_x\ln\beta_x-\beta_x$,
we obtain
$$F(\hat x,\hat y)\ge G_0+\Sigma-\frac{\hat u\hat v+\hat u+\hat v}{L}-\frac12\ln(2\pi\hat x)
-\frac12\ln(2\pi\hat y)-8\ge G_0+\Sigma-2\ell=:T,$$
because $\hat u,\hat v=O(\ln\ell)$ and $\frac12\ln(2\pi\hat x)+\frac12\ln(2\pi\hat y)\le\ell+2$.
Hence $\max_DF\ge T$.

\emph{Step 2: $F<T$ on $D\setminus Q$.} By (R1) and (F4), for every $(x,y)\in D$,
\begin{equation}\label{eq:Fup}
F(x,y)\le\frac{MN-uv}{L}-h(x)-h(y)+2+(n-x)\ln(1-p^y)+(m-y)\ln(1-p^x).
\end{equation}

\emph{Edges.} If $x\ge n-1$, then by (R1), (R4) and $h\ge-1$,
$F\le(yM+2)+(N+1)-(n-1)yL<0<T$. The case $y\ge m-1$ is symmetric. From now on,
$x\le n-1$ and $y\le m-1$.

\emph{Case 1: $x\ge x_0$, $y\ge y_0$.} Then $uv\ge0$, the last two terms of~\eqref{eq:Fup} are
nonpositive and, by (H), $h(x)\ge h(x_0)$ and $h(y)\ge h(y_0)$. Hence $F\le G_0+2<T$, since
$\Sigma-2\ell\to+\infty$.

\emph{Case 2: $x\le x_0$, $y\le y_0$.} Let $\eta=\max(x_0/n,y_0/m)$. Then
$(n-x)\ln(1-p^y)\le-(n-x_0)p^y=-(1-\eta')e^u$ with $0\le\eta'\le\eta$, and similarly for the other
term. Using $uv\ge0$ and (H),
$$F\le G_0+2+g_x(v)+g_y(u),\qquad g_x(v)=\beta_xv-(1-\eta)e^v,\quad g_y(u)=\beta_yu-(1-\eta)e^u.$$
Write $v=\ln\frac{\beta_x}{1-\eta}+s$. Then
$g_x(v)=\beta_x\ln\frac{\beta_x}{1-\eta}-\beta_x-\beta_x(e^s-1-s)\le\beta_x\ln\beta_x-\beta_x+2\eta\beta_x-\beta_x\,\Delta(s)$,
with $\Delta(s)=e^s-1-s\ge0$; similarly for $g_y(u)$, with $u=\ln\frac{\beta_y}{1-\eta}+t$. Therefore,
if $F(x,y)\ge T$, then $\beta_x\Delta(s)+\beta_y\Delta(t)\le2\ell+2+2\eta(\beta_x+\beta_y)\le3\ell$,
hence $\Delta(s)\le3\ell/\beta_x\le4L$ for $n$ large. Since $\Delta(s)\ge|s|-1$, we get $|s|\le4L+1$,
and $|v-\ln\beta_x|\le4L+1+|\ln(1-\eta)|\le\tau$. Likewise $|u-\ln\beta_y|\le\tau$, i.e.\
$(x,y)\in Q$.

\emph{Case 3: $x\ge x_0$, $y\le y_0$ (so $u\ge0$).} We use (F5) in the form
$F=\ln\binom{m}{y}+f_y(x)+(m-y)\ln(1-p^x)$, with
$f_y(x)=\ln\binom{n}{x}+x\ln p^y+(n-x)\ln(1-p^y)$, and the inequality
$\ln\binom{m}{y}\le\frac{MN}{L}-\frac{uM}{L}-h(y)+1$ given by (R1). By (H),
$-h(y)\le-h(y_0)+u\ell_y/L$.

\emph{(i) If $u\le\ell_x-\frac12$.} By (R1), $f_y(x)\le\varphi(x)+1-(n-x)p^y$ with
$\varphi(x)=x(1+u-\ln x)$. Since $\varphi'(x)=u-\ln x\le-\frac12$ for $x\ge x_0$, we have
$\varphi(x)\le\varphi(x_0)-\frac{x-x_0}{2}$, and $\varphi(x_0)=x_0+uM/L-x_0\ln x_0$. Hence
$$F\le\frac{MN}{L}-h(x_0)-h(y)+2-\frac{x-x_0}{2}-(n-x)p^y
\le G_0+\frac{\ell_y}{L}u+2-\frac{x-x_0}{2}-(n-x)p^y.$$
If $x\le n/2$, then $(n-x)p^y\ge e^u/2$ and $\beta_yu-e^u/2\le\beta_y\ln(2\beta_y)-\beta_y$, so
$F\le G_0+(\beta_y\ln\beta_y-\beta_y)+\beta_y\ln2+2<T$, because
$\beta_x\ln\beta_x-\beta_x-\beta_y\ln2-2\ell-2\to+\infty$.
If $x>n/2$, then $F\le G_0+\ell_x\ell_y/L+2-n/8<T$.

\emph{(ii) If $u>\ell_x-\frac12$.} By (R3), $f_y(x)\le1$. The function
$u\mapsto-u(M-\ell_y)/L$ is decreasing, so
$$F\le\frac{MN}{L}-h(y_0)-\frac{u(M-\ell_y)}{L}+2\le
\frac{MN}{L}-h(y_0)-x_0\ell_x+\frac{x_0}{2}+\frac{\ell_x\ell_y}{L}+2
=G_0-\frac{x_0}{2}+\frac{\ell_x\ell_y}{L}+2<T.$$

\emph{Case 4: $x\le x_0$, $y\ge y_0$.} This is Case~3 with the roles of $(n,x,u,x_0,\ell_x)$ and
$(m,y,v,y_0,\ell_y)$ exchanged, using the second factorization in (F5); $G_0$, $\Sigma$ and $T$
are symmetric under this exchange.

\emph{Step 3: strict concavity on $Q$.} We have
$$F_{xx}=-\psi'(x+1)-\psi'(n-x+1)-(m-y)L^2\frac{p^x}{(1-p^x)^2},\qquad
F_{xy}=-L\left(1+\frac{p^x}{1-p^x}+\frac{p^y}{1-p^y}\right),$$
and symmetrically for $F_{yy}$. On $Q$, $p^x=e^v/m$ and $p^y=e^u/n$ tend to $0$, so $|F_{xy}|\le2L$,
while, by (G1), $F_{xx}\le-(1-\eta)L^2e^v\le-(1-\eta)L^2\beta_xe^{-\tau}=-(1-\eta)e^{-\tau}L\,\ell_x$
and $F_{yy}\le-(1-\eta)e^{-\tau}L\,\ell_y$. Hence
$F_{xx}F_{yy}-F_{xy}^2\ge(1-\eta)^2e^{-2\tau}L^2\ell_x\ell_y-4L^2>0$ for $n$ large: the Hessian of
$F$ is negative definite on the convex set $Q$, so $F$ is strictly concave on $Q$ and has at most
one critical point there.

\emph{Conclusion.} $F$ is continuous on the compact set $D$, so it reaches its maximum, which is
at least $T$ by Step~1. By Step~2, every maximizer lies in $Q$, hence in the interior of $D$, so it
is a critical point of $F$. By Step~3, there is at most one critical point in $Q$. Therefore $F$ has
a unique maximizer $(x^\sharp,y^\sharp)$, which is the unique critical point of $F$ in $Q$. Finally,
$(x^\sharp,y^\sharp)\in Q$ means $v^\sharp=\ln\beta_x+O(1)$, i.e.\
$x^\sharp=x_0-\frac{\ln\beta_x}{L}+O(1)=\log m-\log\log\log m+O(1)$, since
$\ln\beta_x/L=\log\beta_x=\log\log\log m$; similarly for $y^\sharp$.
\qed

\begin{remark}
The proof is asymptotic and the threshold $n_0$ it provides is not explicit. It can be very large
when $p$ is small: for instance, Case~1 requires $\Sigma>2\ell+2$, that is roughly
$\ln\log m>L\,e^{1+L}$, which already means $\log_2m\gtrsim43$ for $p=1/2$. This partly comes from
the terms $\frac12\ln(2\pi x)$ discarded in (R1) and could probably be improved. Numerically, the
global maximizer of $F$ lies in $Q$ already for moderate values, e.g.\
$n,m\in\{10^6,10^{12},10^{15}\}$ and $p\in\{0.1,0.5,0.9\}$.
\end{remark}

\subsection{Refined location}

\begin{lemma}\label{lem:max}
For $n$ large enough, let $(x^\sharp,y^\sharp)$ be the global maximizer of $F$ given by
Theorem~\ref{thm:global}. Then
$$x^\sharp=\log m-\log\log\log m+\varepsilon_1,\qquad
y^\sharp=\log n-\log\log\log n+\varepsilon_2,$$
with $0<\varepsilon_1,\varepsilon_2=O\big(\ln\ln\ln n/\ln\ln n\big)$.
More precisely,
$$\varepsilon_1=\frac{\log\log\log n}{\ln\log m}\left(1+O\!\left(\frac{\ln\ln\ln n}{\ln\ln n}\right)\right),
\qquad
\varepsilon_2=\frac{\log\log\log m}{\ln\log n}\left(1+O\!\left(\frac{\ln\ln\ln n}{\ln\ln n}\right)\right).$$
In particular, $\varepsilon_1,\varepsilon_2\to0$, but very slowly. Moreover, $(x^\sharp,y^\sharp)$ is
a strict local maximum: the Hessian of $F$ is negative definite there.
\end{lemma}

\begin{proof}
Write $(x,y)=(x^\sharp,y^\sharp)$, with $u=N-yL$ and $v=M-xL$. By Theorem~\ref{thm:global},
$(x,y)\in Q$, so $u=\ln\beta_y+O(1)$ and $v=\ln\beta_x+O(1)$; in particular $u,v=O(\ln\ell)$,
$e^u,e^v=O(\ell)$, $x\le2x_0$ and $y\le2y_0$ for $n$ large. The last claim of the lemma was
proved in Step~3 of the proof of Theorem~\ref{thm:global}.

\emph{The critical equations.} Differentiating $F$ gives
\begin{align*}
F_x&=\psi(n-x+1)-\psi(x+1)-yL-\ln(1-p^y)+(m-y)L\frac{p^x}{1-p^x},\\
F_y&=\psi(m-y+1)-\psi(y+1)-xL-\ln(1-p^x)+(n-x)L\frac{p^y}{1-p^y}.
\end{align*}
We estimate the terms of $F_x$ at $(x,y)$, for $n$ large.
\begin{itemize}
\item By (G1), $\ln(n-x)\le\psi(n-x+1)\le\ln(n+1)$, hence $|\psi(n-x+1)-N|\le2x/n$.
\item By (G1), $\ln x\le\psi(x+1)\le\ln(x+1)\le\ln x+1/x$. Moreover,
$\ln x=\ell_x+\ln\big(1-\frac{v}{Lx_0}\big)$, so $|\ln x-\ell_x|\le2|v|/(Lx_0)$.
Hence $|\psi(x+1)-\ell_x|\le1/x+2|v|/(Lx_0)$.
\item $yL=N-u$.
\item $0\le-\ln(1-p^y)\le2p^y=2e^u/n$.
\item $(m-y)L\frac{p^x}{1-p^x}=Le^v\cdot\frac{1-y/m}{1-p^x}$, and the last factor lies in
$[1-2y_0/m,\,1+2e^v/m]$.
\end{itemize}
Since $x_0,y_0\asymp\ln n$ and $u,v=O(\ln\ell)$, all the error terms above are
$O(\ln\ell/\ln n)$. Therefore, $F_x=0$ reads
\begin{equation}\label{eq:crit1}
L\,e^{v}=\ell_x-u+\rho_1,\qquad\text{and symmetrically}\qquad L\,e^{u}=\ell_y-v+\rho_2,
\end{equation}
with $|\rho_1|,|\rho_2|\le\epsilon_n:=c_0\ln\ell/\ln n$ for some constant $c_0$ depending only on $p$
and $\alpha$.

\emph{Solving for $v$.} Let $w=(u-\rho_1)/\ell_x$. Since $u=\ln\beta_y+O(1)=O(\ln\ell)$ tends to
$+\infty$ and $\rho_1\to0$, we have $0<w<1/2$ for $n$ large. By~\eqref{eq:crit1},
$e^v=\frac{\ell_x}{L}(1-w)=\beta_x(1-w)$, hence $v=\ln\beta_x+\ln(1-w)$. Recall that
$\log\log\log m=\log\beta_x=\ln\beta_x/L$ (indeed $\beta_x=\log x_0=\log\log m$). Therefore,
$$\varepsilon_1:=x-\big(\log m-\log\log\log m\big)=\Big(x_0-\frac vL\Big)-x_0+\frac{\ln\beta_x}{L}
=-\frac{\ln(1-w)}{L}.$$
Since $w\le-\ln(1-w)\le 2w$ for $w\in[0,1/2]$, we get
$0<w/L\le\varepsilon_1\le2w/L=O(\ln\ell/\ell)=O(\ln\ln\ln n/\ln\ln n)$.

\emph{Refinement.} Symmetrically, $u=\ln\beta_y+\ln(1-w')$ with $w'=(v-\rho_2)/\ell_y\in\,]0,1/2[$,
so $|u-\ln\beta_y|\le2w'=O(\ln\ell/\ell)$. Hence
$w=\big(\ln\beta_y+O(\ln\ell/\ell)\big)/\ell_x$, and $-\ln(1-w)=w+O(w^2)$ gives
$$\varepsilon_1=\frac{\ln\beta_y}{L\,\ell_x}\left(1+O\!\left(\frac{\ln\ell}{\ell}\right)\right).$$
Finally, $\ln\beta_y/L=\log\beta_y=\log\log\log n$, $\ell_x=\ln x_0=\ln\log m$, and
$\ln\ell/\ell=O(\ln\ln\ln n/\ln\ln n)$. The statements for $\varepsilon_2$ follow by symmetry.
\end{proof}

\section{Second-order expansion and distribution of closed patterns}\label{sec:second}

We keep the notation of Section~\ref{sec:global}; recall that
$G_0=\frac{MN}{L}-h(x_0)-h(y_0)$ and
$\Sigma=(\beta_x\ln\beta_x-\beta_x)+(\beta_y\ln\beta_y-\beta_y)$, with $\beta_x=\log\log m$
and $\beta_y=\log\log n$.

\begin{theorem}\label{thm:second}
With $\ln m=\alpha\ln n+O(1)$ and $p\in\,]0,1[$ fixed,
$$\ln\mathbb{E}(C)=G_0+\Sigma+O(\ln\ln n),$$
that is,
\begin{multline*}
\ln\mathbb{E}(C)=\frac{1}{L}\left(\ln n\ln m-\ln m\ln\frac{\ln m}{L}-\ln n\ln\frac{\ln n}{L}
+\ln n+\ln m\right)\\
+\log\log m\,\big(\ln\log\log m-1\big)+\log\log n\,\big(\ln\log\log n-1\big)+O(\ln\ln n).
\end{multline*}
In particular, since $\Sigma=O(\ln\ln n\,\ln\ln\ln n)$,
$$\ln\mathbb{E}(C)=\frac{1}{L}\left(\ln n\ln m-\ln m\ln\frac{\ln m}{L}-\ln n\ln\frac{\ln n}{L}
+\ln n+\ln m\right)+O(\ln\ln n\,\ln\ln\ln n).$$
\end{theorem}

\begin{proof}
\emph{Lower bound.} Let $\tilde x=\lceil\hat x\rceil$ and $\tilde y=\lceil\hat y\rceil$, where
$(\hat x,\hat y)$ is the point of Step~1 of the proof of Theorem~\ref{thm:global}. Then
$\tilde v=M-\tilde xL\in\,]\ln\beta_x-L,\ln\beta_x]$ and similarly for $\tilde u$; in particular,
$0\le\tilde u,\tilde v=O(\ln\ell)$ for $n$ large. The computation of Step~1 applies verbatim at
$(\tilde x,\tilde y)$ and gives
$$\ln\kappa(n,m,\tilde x,\tilde y,p)\ge G_0+(\beta_x\tilde v-e^{\tilde v})+(\beta_y\tilde u-e^{\tilde u})
-\frac{\tilde u\tilde v+\tilde u+\tilde v}{L}-\frac12\ln(2\pi\tilde x)-\frac12\ln(2\pi\tilde y)-8.$$
Writing $\tilde v=\ln\beta_x-s$ with $s\in[0,L[$, we get
$\beta_x\tilde v-e^{\tilde v}=\beta_x\ln\beta_x-\beta_x-\beta_x(s+e^{-s}-1)\ge
\beta_x\ln\beta_x-\beta_x-L\beta_x=\beta_x\ln\beta_x-\beta_x-\ell_x$, and similarly for $\tilde u$.
The remaining terms are $O((\ln\ell)^2)$ or at least $-\ell-2$. Hence
$\ln\mathbb{E}(C)\ge\ln\kappa(n,m,\tilde x,\tilde y,p)\ge G_0+\Sigma-4\ell$ for $n$ large.

\emph{Upper bound.} Let $K=\min(x_0,y_0)$ and split the integer points $(x,y)$, $x,y\ge1$, into
the box $B=\{x\le x_0+K,\ y\le y_0+K\}$ and the two sets $\mathcal{R}_1=\{x>x_0+K\}$ and
$\mathcal{R}_2=\{y>y_0+K\}$.

\emph{The box.} By Theorem~\ref{thm:global}, the maximum of $F$ on $D$ is reached in $Q$, which lies
in the region of Case~2 of Step~2; the bound of Case~2 then gives
$\max F\le G_0+2+\Sigma+2\eta(\beta_x+\beta_y)\le G_0+\Sigma+3$. Since $|B|\le4x_0y_0$, the sum of
$\kappa$ over $B$ is at most $4x_0y_0\,e^{G_0+\Sigma+3}$.

\emph{The set $\mathcal{R}_1$, with $y\ge y_0$.} The bound of Case~1, together with (H), gives
$\ln\kappa\le G_0+2-(x-x_0)\ell_x-(y-y_0)\ell_y$ for $x\ge x_0$, $y\ge y_0$ (this does not use
$x\le n-1$). Summing two geometric series, the contribution of these points is at most
$4e^{G_0+2-K\ell_x}\le e^{G_0}$ for $n$ large.

\emph{The set $\mathcal{R}_1$, with $y<y_0$ (so $u>0$).} If $u\le\ell_x-\frac12$, the first
inequality of Case~3(i) holds for every real $x\in[x_0,n]$ (it only uses (R1)) and gives
$\ln\kappa\le G_0+\ell_x\ell_y/L+2-(x-x_0)/2$; summing over $x>x_0+K$ and over the at most $y_0$
values of $y$, the contribution is at most $3y_0\,e^{G_0+\ell_x\ell_y/L+2-K/2}\le e^{G_0}$ for $n$
large. If $u>\ell_x-\frac12$, we sum over all $x$ at once: by (F5),
$\sum_{x=0}^n\kappa(n,m,x,y,p)\le\binom{m}{y}\sum_{x}b_{n,p^y}(x)\le\binom{m}{y}$, and the
computation of Case~3(ii) shows that
$\ln\binom{m}{y}\le G_0-x_0/2+\ell_x\ell_y/L+1$. Summing over the at most $y_0$ values of $y$, the
contribution is at most $y_0e^{G_0-x_0/2+\ell_x\ell_y/L+1}\le e^{G_0}$ for $n$ large.

\emph{The set $\mathcal{R}_2$} is handled symmetrically, using Cases~1 and~4.

\emph{Conclusion.} Altogether,
$\mathbb{E}(C)\le2+4x_0y_0\,e^{G_0+\Sigma+3}+6e^{G_0}$, hence
$\ln\mathbb{E}(C)\le G_0+\Sigma+\ln(x_0y_0)+O(1)=G_0+\Sigma+O(\ln\ln n)$. Finally,
$G_0=\frac1L\big(MN-M\ln\frac ML-N\ln\frac NL+M+N\big)$, and
$\Sigma=O(\beta_x\ln\beta_x+\beta_y\ln\beta_y)=O(\ln\ln n\,\ln\ln\ln n)$.
\end{proof}

\begin{remark}
Numerical evaluations of~\eqref{eq:EC} agree with Theorem~\ref{thm:second}: for $p=1/2$ and
$n=m=10^{k}$ with $k\in\{6,12,24,48,96\}$, the difference $\ln\mathbb{E}(C)-G_0-\Sigma$ equals
$-5.4$, $-7.2$, $-8.9$, $-10.6$ and $-12.2$ respectively. These values are explained by
Theorem~\ref{thm:precise} and Corollary~\ref{cor:osc} below. The term $\Sigma$
cannot be dropped in practice: for $p=0.9$ and $n=m=10^{12}$, $\ln\mathbb{E}(C)-G_0\approx+185$,
while $\ln\mathbb{E}(C)-G_0-\Sigma\approx-129$.
\end{remark}

The proof also shows where the closed patterns are. For $\tau'>0$, let
$$W_{\tau'}=\big\{(x,y)\in\mathbb{N}^2 : |v-\ln\beta_x|\le\tau',\ |u-\ln\beta_y|\le\tau'\big\},$$
the set of sizes $x=\log m-\log\log\log m+O(1)$ and supports $y=\log n-\log\log\log n+O(1)$.
From Corollary~\ref{cor:lhote} on, $\tau'=2+14L$ is fixed, and we simply write $W=W_{\tau'}$; note
that $W$ has at most $(2\tau'/L+1)^2=O(1)$ elements. For a threshold $\gamma\ge1$, let $C_\gamma$ be
the number of $\gamma$-closed patterns, i.e.\ closed patterns with a support of size at least
$\gamma$.

\begin{corollary}\label{cor:lhote}
Let $\tau'=2+14L$. Then
$$\sum_{(x,y)\in W_{\tau'}}\kappa(n,m,x,y,p)=\big(1-o(1)\big)\,\mathbb{E}(C).$$
Consequently, for every fixed $\gamma\ge1$,
$\mathbb{E}(C_\gamma)\sim\mathbb{E}(C)\sim\sum_{(x,y)\in W_{\tau'}}\kappa(n,m,x,y,p)$: on average,
almost all ($\gamma$-)closed patterns have $\log m-\log\log\log m+O(1)$ attributes and a support of
size $\log n-\log\log\log n+O(1)$.
\end{corollary}

\begin{proof}
By the lower bound of Theorem~\ref{thm:second}, $\mathbb{E}(C)\ge e^{G_0+\Sigma-4\ell}$. In the
proof of the upper bound, the contribution of $\mathcal{R}_1\cup\mathcal{R}_2$ is at most
$6e^{G_0}$, which is $o(\mathbb{E}(C))$ because $\Sigma-4\ell\to+\infty$. It remains to bound the
points of $B\setminus W_{\tau'}$, whose number is at most $4x_0y_0=e^{2\ell+O(1)}$.
Points of Case~1 satisfy $\ln\kappa\le G_0+2$. Points of Case~3 in $B$ have $x\le n/2$, so
$\ln\kappa\le\max\big(G_0+(\beta_y\ln\beta_y-\beta_y)+\beta_y\ln2+2,\ G_0-x_0/2+\ell_x\ell_y/L+2\big)
=G_0+\Sigma-(\beta_x\ln\beta_x-\beta_x)+O(\ell)$; symmetrically for Case~4. Since
$\beta_x\ln\beta_x/\ell\to+\infty$ and $\beta_y\ln\beta_y/\ell\to+\infty$, the total contribution
of these points is $o(\mathbb{E}(C))$. Finally, for a point of Case~2 outside $W_{\tau'}$, say with
$|v-\ln\beta_x|>\tau'$, the parameter $s$ of Case~2 satisfies $|s|\ge\tau'-1$, hence
$\Delta(s)\ge\tau'-2$ and $\ln\kappa\le G_0+\Sigma+3-(\tau'-2)\beta_x$. Since
$\tau'=2+14L$, we get $(\tau'-2)\beta_x=14\,\ell_x\ge7\ell$ for $n$ large, so these points
contribute at most $e^{2\ell+O(1)}e^{G_0+\Sigma+3-7\ell}=o(e^{G_0+\Sigma-4\ell})$. This proves the
first claim. For the second one, note that $W_{\tau'}\subseteq\{y\ge\gamma\}$ for $n$ large, so
$\sum_{W_{\tau'}}\kappa\le\mathbb{E}(C_\gamma)\le\mathbb{E}(C)$.
\end{proof}

Corollary~\ref{cor:lhote} solves the first open problem of~\cite[Section~5]{LhoteRS05} in the
following precise form: in our notation, the closed patterns that dominate on average have a size
and a support at bounded distance from $\log m-\log\log\log m$ and $\log n-\log\log\log n$, which are
$\log m\,(1+o(1))$ and $\log n\,(1+o(1))$.

Theorem~\ref{thm:global} and Lemma~\ref{lem:max} concern the maximizer of the Gamma interpolation
$F$. Since sizes are integers, an $o(1)$ location is not meaningful for the maximizer of $\kappa$
over integer points; the proof of Corollary~\ref{cor:lhote} gives the following.

\begin{corollary}\label{cor:discrete}
For $n$ large enough, every integer point $(x^\natural,y^\natural)$ maximizing $\kappa(n,m,x,y,p)$
over $1\le x\le n$, $1\le y\le m$ lies in $W_{\tau'}$. Consequently, $|x^\natural-x^\sharp|=O(1)$,
$|y^\natural-y^\sharp|=O(1)$, and
$$x^\natural=\log m-\log\log\log m+O(1),\qquad y^\natural=\log n-\log\log\log n+O(1).$$
\end{corollary}

\begin{proof}
By the proof of the lower bound of Theorem~\ref{thm:second},
$\max_{x,y}\kappa\ge\kappa(n,m,\tilde x,\tilde y,p)\ge e^{G_0+\Sigma-4\ell}$. The proofs of
Theorem~\ref{thm:second} and Corollary~\ref{cor:lhote} bound each individual term outside
$W_{\tau'}$ as follows: a term with $(x,y)\in\mathcal{R}_1\cup\mathcal{R}_2$ is at most the
corresponding partial sum, hence at most $6e^{G_0}$; a term of $B$ in Case~1 is at most
$e^{G_0+2}$; a term of $B$ in Case~3 or~4 is at most
$e^{G_0+\Sigma-\min(\beta_x\ln\beta_x-\beta_x,\,\beta_y\ln\beta_y-\beta_y)+O(\ell)}$;
and a term of $B$ in Case~2 outside $W_{\tau'}$ is at most $e^{G_0+\Sigma+3-7\ell}$. Since
$\Sigma/\ell\to+\infty$ and $\beta_x\ln\beta_x/\ell,\ \beta_y\ln\beta_y/\ell\to+\infty$, all these
bounds are smaller than $e^{G_0+\Sigma-4\ell}$ for $n$ large, so $(x^\natural,y^\natural)\in W_{\tau'}$.
Finally, $(x^\sharp,y^\sharp)\in Q$, and both $Q$ and $W_{\tau'}$ are defined by
$|v-\ln\beta_x|,|u-\ln\beta_y|=O(1)$; as $x=x_0-v/L$ and $y=y_0-u/L$, this gives
$|x^\natural-x^\sharp|\le(\tau+\tau')/L$ and $|y^\natural-y^\sharp|\le(\tau+\tau')/L$.
\end{proof}

Our argument does not decide whether $(x^\natural,y^\natural)$ is always one of the integer
neighbours of $(x^\sharp,y^\sharp)$: on $Q$, the curvature of $F$ is of order $\ln\ln n$ in each
direction, but it varies by a factor of order $1/p$ when $x$ or $y$ moves by one unit, so strict
concavity alone only yields a distance $O(1)$. Theorem~\ref{thm:precise} below reduces this
question, up to near-ties, to the maximization of the explicit function $\Phi$ over a lattice.

\subsection{Asymptotics up to a factor $1+o(1)$}

The remainder $O(\ln\ln n)$ of Theorem~\ref{thm:second} can be made explicit. Let
$$\Phi(u,v)=\beta_yu-e^u+\beta_xv-e^v-\frac{uv}{L},$$
so that $\Sigma=\max_{u,v}\big(\beta_yu-e^u+\beta_xv-e^v\big)$ is the maximum of $\Phi$ without
its coupling term. As before, $u=N-yL$ and $v=M-xL$.

\begin{theorem}\label{thm:precise}
With $\ln m=\alpha\ln n+O(1)$ and $p\in\,]0,1[$ fixed,
$$\mathbb{E}(C)=\big(1+o(1)\big)\,\frac{e^{G_0}}{2\pi\sqrt{x_0y_0}}
\sum_{(x,y)\in W}e^{\Phi(N-yL,\,M-xL)}.$$
Consequently, with $\Phi_{\max}=\max_{(x,y)\in W}\Phi(N-yL,M-xL)$,
$$\ln\mathbb{E}(C)=G_0-\tfrac12\ln(x_0y_0)+\Phi_{\max}+O(1).$$
\end{theorem}

\begin{proof}
By Corollary~\ref{cor:lhote}, it suffices to show that, uniformly for $(x,y)\in W$,
$$\ln\kappa(n,m,x,y,p)=G_0-\ln\big(2\pi\sqrt{x_0y_0}\big)+\Phi(u,v)+O\Big(\frac{(\ln\ell)^2}{\ln n}\Big).$$
On $W$, $|u|,|v|=O(\ln\ell)$ and $x=x_0-v/L$, $y=y_0-u/L$ are of order $\ln n$. We have:
\begin{itemize}
\item $\ln\binom nx=xN-\ln\Gamma(x+1)+O(x^2/n)$, since
$0\ge\ln\big((n)_x/n^x\big)=\sum_{i<x}\ln(1-i/n)\ge-x^2/n$;
\item $\ln\Gamma(x+1)=h(x)+\frac12\ln(2\pi x)+O(1/x)$ by (G2);
\item $h(x)=h(x_0)-\beta_xv+O\big(v^2/(L^2x_0)\big)$, since $h(x)-h(x_0)-(x-x_0)\ln x_0
=\int_{x_0}^x(\ln t-\ln x_0)\,dt$, and $\frac12\ln(2\pi x)=\frac12\ln(2\pi x_0)+O\big(|v|/(Lx_0)\big)$;
\item $(n-x)\ln(1-p^y)=-e^u+O\big((xe^u+e^{2u})/n\big)$, since $np^y=e^u$, $p^y\le1/2$ and
$\ln(1-t)=-t+O(t^2)$ on $[0,1/2]$;
\item $xN+yM-xyL=(MN-uv)/L$ by (F4).
\end{itemize}
The same holds for $y$, with the roles of $(n,x,u)$ and $(m,y,v)$ exchanged. Summing these
estimates gives the claim, since $G_0=MN/L-h(x_0)-h(y_0)$. Finally, $W$ has $O(1)$ elements, so the
logarithm of the sum is $\Phi_{\max}+O(1)$.
\end{proof}

The maximum $\Phi_{\max}$ can be expanded explicitly. Let $\Delta(s)=e^s-1-s$ and, for $\xi\in\mathbb{R}$,
$$\delta_L(\xi)=\min_{k\in\mathbb{Z}}\Delta\big(L(\xi-k)\big).$$
The function $\delta_L$ is continuous, $1$-periodic, vanishes at the integers, and its maximum is
$c_L=\lambda_L-1-\ln\lambda_L>0$, with $\lambda_L=L/(e^L-1)$, attained when the two lattice points
around the minimum of $\Delta$ give the same value. Let
$$\xi_x=\log m-\log\log\log m,\qquad\xi_y=\log n-\log\log\log n .$$

\begin{corollary}\label{cor:osc}
With $\ln m=\alpha\ln n+O(1)$ and $p\in\,]0,1[$ fixed,
$$\ln\mathbb{E}(C)=G_0+\Sigma-\tfrac12\ln(x_0y_0)-\frac{\ln\beta_x\,\ln\beta_y}{L}
-\beta_x\,\delta_L(\xi_x)-\beta_y\,\delta_L(\xi_y)+O(\ln\ln\ln n).$$
In particular, for $m=n$, the remainder $r(n)=\ln\mathbb{E}(C)-G_0-\Sigma$ satisfies
$$\frac{r(n)}{\ln\ln n}=-1-\frac2L\,\delta_L(\xi_n)+o(1),\qquad
\xi_n=\log n-\log\log\log n,$$
and the set of limit points of $r(n)/\ln\ln n$ is the whole interval
$\big[-1-\frac{2c_L}{L},\,-1\big]$. In particular,
$$\liminf_{n\to\infty}\frac{r(n)}{\ln\ln n}=-1-\frac{2c_L}{L},\qquad
\limsup_{n\to\infty}\frac{r(n)}{\ln\ln n}=-1,$$
and there is no constant $c$ such that $r(n)=c\ln\ln n+o(\ln\ln n)$.
\end{corollary}

\begin{proof}
For $(x,y)\in W$, write $v=\ln\beta_x+s_v$ and $u=\ln\beta_y+s_u$, with $|s_u|,|s_v|\le\tau'$.
Since $\beta_xv-e^v=\beta_x\ln\beta_x-\beta_x-\beta_x\Delta(s_v)$, and similarly for $u$,
$$\Phi(u,v)=\Sigma-\frac{\ln\beta_x\ln\beta_y}{L}-\beta_x\Delta(s_v)-\beta_y\Delta(s_u)+O(\ln\ell),$$
because $\ln\beta_x,\ln\beta_y=O(\ln\ell)$ and $s_u,s_v$ are bounded. Moreover,
$s_v=M-xL-\ln\beta_x=L(\xi_x-x)$, so $s_v$ ranges over $L(\xi_x-\mathbb{Z})\cap[-\tau',\tau']$ when $x$
varies, and independently $s_u$ ranges over $L(\xi_y-\mathbb{Z})\cap[-\tau',\tau']$. Since $\Delta$ is
convex with minimum at $0$, its minimum over $L(\xi_x-\mathbb{Z})$ is attained at a point of
$[-L,L]\subseteq[-\tau',\tau']$ and equals $\delta_L(\xi_x)$. Hence
$\Phi_{\max}=\Sigma-\ln\beta_x\ln\beta_y/L-\beta_x\delta_L(\xi_x)-\beta_y\delta_L(\xi_y)+O(\ln\ell)$,
and Theorem~\ref{thm:precise} gives the expansion, as $\ln\ell=O(\ln\ln\ln n)$.

For $m=n$, we have $\xi_x=\xi_y=\xi_n$, $\frac12\ln(x_0y_0)=\ln\ln n+O(1)$,
$2\beta_x=\frac2L\ln\ln n+O(1)$ and $\ln\beta_x\ln\beta_y/L=o(\ln\ln n)$, so
$r(n)/\ln\ln n=-1-\frac{2}{L}\delta_L(\xi_n)+o(1)$.

It remains to show that every $\theta\in[0,1)$ is a limit point of the fractional parts
$\{\xi_n\}$. As $n\to\infty$, $\xi_n\to\infty$ and, since
$\xi_n=\frac{\ln n}{L}-\frac1L\ln\big(\frac1L\ln\frac{\ln n}{L}\big)$, $\xi_{n+1}-\xi_n\sim\frac1{Ln}\to0$.
Fix $\varepsilon>0$ and $n_0$ such that $|\xi_{n+1}-\xi_n|<\varepsilon$ for $n\ge n_0$. For every
integer $k$ with $k+\theta>\xi_{n_0}$, let $n_k$ be the smallest $n>n_0$ such that
$\xi_n\ge k+\theta$. Then $\xi_{n_k-1}<k+\theta$, hence $0\le\xi_{n_k}-(k+\theta)<\varepsilon$, and
$n_k\to\infty$ as $k\to\infty$. Hence $\theta$ is a limit point of $\{\xi_n\}$ (approached from the
right; for $\theta=0$ this gives limit points $0$ or $1$, both equivalent for the $1$-periodic
function $\delta_L$). Since $\delta_L$ is continuous and $1$-periodic, the limit points of
$\delta_L(\xi_n)$ are exactly the values of $\delta_L$, that is the interval $[0,c_L]$, which gives the
set of limit points of $r(n)/\ln\ln n$.
\end{proof}

\begin{remark}
Theorem~\ref{thm:precise} is accurate in practice: for $n=m=10^k$ with $k\in\{6,12,24,48,96\}$, the
logarithm of its right-hand side differs from $\ln\mathbb{E}(C)$ by less than $0.1$ for $p=1/2$ and
$p=0.1$; for $p=0.9$, the error decreases from $5.9$ to $0.55$, in agreement with the error term
$(\ln\ell)^2/(L^2x_0)$ of the proof. The oscillation of Corollary~\ref{cor:osc} has amplitude of order
$\ln\ln n$ asymptotically, but it is numerically visible only when the lattice step $L$ is large
compared with the width $\beta_x^{-1/2}$ of the peak of $e^{\beta_xv-e^v}$. For $p=1/2$ and $n=m$
between $10^{40}$ and $10^{41}$, the quantity $\ln\mathbb{E}(C)-G_0+\frac12\ln(x_0y_0)$ varies by
less than $0.1$, whereas for $p=0.1$ it varies between $-4.19$ and $-3.31$.
\end{remark}

\subsection{Concentration}

All the previous results concern the expectation of $C$. We now show that $C$ itself is
concentrated around its mean. Let $C_W$ be the number of closed patterns $(X,Y)$ with
$(|X|,|Y|)\in W$.

\begin{theorem}\label{thm:conc}
With $\ln m=\alpha\ln n+O(1)$ and $p\in\,]0,1[$ fixed, there is a constant $c_2$, depending only on $p$ and
$\alpha$, such that
$$\frac{\mathrm{Var}(C_W)}{\mathbb{E}(C_W)^2}=O\Big((\ln n)^{c_2}\big(n^{-1}+m^{-1}\big)\Big).$$
Consequently, $\mathbb{E}\,|C-\mathbb{E}(C)|=o(\mathbb{E}(C))$, i.e.\ $C/\mathbb{E}(C)\to1$ in $L^1$
and in probability, $C_W/C\to1$ in probability, and
$\ln C=G_0+\Sigma+O(\ln\ln n)$ with probability $1-o(1)$.
\end{theorem}

\begin{proof}
For $(x,y)\in W_{\tau'}$, let
$\mu(x,y)=(1-p^y)^{n-x}(1-p^x)^{m-y}$, so that a given pattern of size $(x,y)$ is closed with
probability $p^{xy}\mu(x,y)$, and $\kappa(n,m,x,y,p)=\binom nx\binom my p^{xy}\mu(x,y)$. For $n$
large, every $(x,y)\in W_{\tau'}$ satisfies $x_0/2\le x<x_0$, $y_0/2\le y<y_0$,
$e^u\le e^{\tau'}\beta_y$, $e^v\le e^{\tau'}\beta_x$ and $p^x,p^y\le1/2$. Hence, by (F2),
$\mu(x,y)\ge\exp\big(-2(e^u+e^v)\big)\ge\exp\big(-2e^{\tau'}(\beta_x+\beta_y)\big)$, and since
$\beta_x,\beta_y=O(\ln\ln n)$, there is a constant $c_2$ with $1/\mu(x,y)\le(\ln n)^{c_2/2}$.

We have $\mathbb{E}(C_W^2)=\sum\mathbb{P}(P\text{ and }P'\text{ are closed})$, over all ordered pairs
of patterns $P=(X,Y)$ and $P'=(X',Y')$ with sizes $(x,y),(x',y')\in W_{\tau'}$, including $P=P'$.
Let $a=|X\cap X'|$ and $b=|Y\cap Y'|$.

\emph{Pairs with $(a,b)\ne(0,0)$.} Dropping the maximality conditions,
$$\mathbb{P}(P,P'\text{ closed})\le p^{xy+x'y'-ab}=p^{xy}\mu(x,y)\,p^{x'y'}\mu(x',y')\,
\frac{p^{-ab}}{\mu(x,y)\mu(x',y')}.$$
For fixed $(X,Y)$ and sizes $(x',y')$, the number of
$(X',Y')$ with overlaps $(a,b)$ is $\binom n{x'}\binom m{y'}h_ah'_b$, where $h_a$ is the
probability that a uniform $x'$-subset of $\mathcal{A}$ meets $X$ in exactly $a$ elements, and
similarly for $h'_b$. By a union bound over the $a$-subsets of $X$,
$$h_a\le\binom xa\frac{(x')_a}{(n)_a}\le\left(\frac{xx'}{n}\right)^a\le\left(\frac{x_0^2}{n}\right)^a,$$
where $(r)_a=r(r-1)\cdots(r-a+1)$, and similarly $h'_b\le(y_0^2/m)^b$. Moreover, since $0\le a<x_0$ and $0\le b<y_0$,
$$abL-aN-bM=L(x_0-a)(y_0-b)-\frac{MN}{L}\le-\max(aN,bM)\le-\frac{aN+bM}{2}.$$
We distinguish the axes from the rest. If $b=0$, then $p^{-ab}=1$ and the terms sum to at most
$\sum_{a\ge1}(x_0^2/n)^a=O(x_0^2/n)$; similarly, the terms with $a=0$ sum to $O(y_0^2/m)$. If
$a,b\ge1$, the bound above gives
$h_ah'_bp^{-ab}\le(x_0^2/\sqrt n)^a(y_0^2/\sqrt m)^b$, and these terms sum to
$O\big(x_0^2y_0^2/\sqrt{nm}\big)$. Since $\sqrt{nm}\ge\min(n,m)$ and $x_0,y_0=O(\ln n)$,
$$\sum_{(a,b)\ne(0,0)}h_ah'_bp^{-ab}=O\Big((\ln n)^4\Big(\frac1n+\frac1m\Big)\Big),$$
and the contribution of these pairs to $\mathbb{E}(C_W^2)$ is at most
$O\big((\ln n)^{c_2}(n^{-1}+m^{-1})\big)\,\mathbb{E}(C_W)^2$, after enlarging $c_2$ if needed.

\emph{Pairs with $(a,b)=(0,0)$.} Each closedness condition is an event on a set of entries: the
rectangles $X\times Y$ and $X'\times Y'$; for $i\notin X$, ``$\{i\}\times Y$ contains a $0$''; for
$j\notin Y$, ``$X\times\{j\}$ contains a $0$''; and similarly for $P'$. Since $X\cap X'=\emptyset$
and $Y\cap Y'=\emptyset$, two of these sets of entries can only intersect inside the two crossed
blocks $X'\times Y$ and $X\times Y'$. The block $X'\times Y$ carries exactly the conditions ``no
attribute $i\in X'$ is full on $Y$'' (for $P$) and ``no transaction $j\in Y$ is full on $X'$'' (for
$P'$); similarly for $X\times Y'$. For integers $r,s\ge1$, let $q_{r,s}$ be the probability that an
$r\times s$ matrix with independent Bernoulli($p$) entries has no row and no column full of $1$s.
All the other conditions concern pairwise disjoint sets of entries, disjoint from the two crossed
blocks, so that the joint probability factorizes exactly:
$$\frac{\mathbb{P}(P,P'\text{ closed})}{\mathbb{P}(P\text{ closed})\,\mathbb{P}(P'\text{ closed})}
=\frac{q_{x',y}\;q_{x,y'}}{(1-p^y)^{x'}(1-p^{x'})^{y}\,(1-p^{y'})^{x}(1-p^{x})^{y'}}.$$
Since $q_{r,s}\le1$ and $p^x,p^y,p^{x'},p^{y'}\le1/2$, (F2) bounds this ratio by
$\exp\big(2(x'p^y+yp^{x'}+xp^{y'}+y'p^x)\big)$. On $W$, $p^y=e^u/n\le e^{\tau'}\beta_y/n$ and
$p^x=e^v/m\le e^{\tau'}\beta_x/m$, with $\beta_x,\beta_y=O(\ln\ln n)$, while $x,x'\le x_0$ and
$y,y'\le y_0$. Hence the ratio is
$$1+O\Big(\frac{\ln m\,\ln\ln n}{n}+\frac{\ln n\,\ln\ln n}{m}\Big)$$
uniformly, and summing over these pairs gives at most $\mathbb{E}(C_W)^2$ times this factor.

Altogether, $\mathbb{E}(C_W^2)\le\mathbb{E}(C_W)^2\big(1+O((\ln n)^{c_2}(n^{-1}+m^{-1}))\big)$,
which is the bound on $\mathrm{Var}(C_W)$.

For the consequences, let $C'=C-C_W\ge0$. By Corollary~\ref{cor:lhote},
$\mathbb{E}(C')=o(\mathbb{E}(C))$ and $\mathbb{E}(C_W)\sim\mathbb{E}(C)$. Hence
$$\mathbb{E}\,|C-\mathbb{E}(C)|\le\mathbb{E}\,|C_W-\mathbb{E}(C_W)|+2\,\mathbb{E}(C')
\le\sqrt{\mathrm{Var}(C_W)}+2\,\mathbb{E}(C')=o(\mathbb{E}(C)).$$
By Markov's inequality, $C'/\mathbb{E}(C)\to0$ in probability, so $C_W/C\to1$ in probability.
Finally, $\ln C-\ln\mathbb{E}(C)\to0$ in probability, and Theorem~\ref{thm:second} gives the last
claim.
\end{proof}

\begin{remark}
Theorem~\ref{thm:conc} does not rely on the exact variance formula of~\cite{EmilionL09}. It turns
Corollary~\ref{cor:lhote} into a statement about a typical database: with probability $1-o(1)$,
a proportion $1-o(1)$ of the closed patterns have $\log m-\log\log\log m+O(1)$ attributes and a
support of size $\log n-\log\log\log n+O(1)$. The restriction to $W_{\tau'}$ is essential to the
proof: for atypical sizes, the maximality factor $\mu(x,y)$ can be very small, and the crude bound
used for overlapping pairs is no longer sufficient. In particular, we do not claim that
$\mathrm{Var}(C)=o(\mathbb{E}(C)^2)$ for the full count. In terms of standard deviation,
Theorem~\ref{thm:conc} gives $\sqrt{\mathrm{Var}(C_W)}/\mathbb{E}(C_W)=O\big((\ln n)^{c_2/2}
(n^{-1/2}+m^{-1/2})\big)$; we do not know whether this order is sharp.
\end{remark}

\section{Higher dimensions}\label{sec:dim}

Let $d\ge3$ be fixed. We now consider a random binary tensor
$\chi=(\chi_{a_1,\dots,a_d})$ indexed by $\mathcal{A}_1\times\dots\times\mathcal{A}_d$, with
$|\mathcal{A}_i|=n_i$, whose entries are independent Bernoulli variables of parameter
$p\in\,]0,1[$. As before, we let $n\to\infty$, and we assume that the $n_i=n_i(n)$ are integers with
$\ln n_i=\alpha_i\ln n+O(1)$ for fixed $\alpha_i>0$. We set
$$N=\ln n,\qquad L=\ln(1/p),\qquad A=1+\max_i\alpha_i,\qquad
\alpha_{(1)}\alpha_{(2)}=\max_{j\ne k}\alpha_j\alpha_k ,$$
so that $n_i\le n^A$ for $n$ large.
In this section, all constants depend only on $d$, $p$ and the $\alpha_i$.

\subsection{Closed boxes}

A \emph{closed box} is a tuple $(X_1,\dots,X_d)$ with $X_i\subseteq\mathcal{A}_i$ such that
$\chi=1$ on $X_1\times\dots\times X_d$ and, for every $i$ and every $a\in\mathcal{A}_i\setminus X_i$,
the slice $X_1\times\dots\times\{a\}\times\dots\times X_d$ ($a$ in position $i$) contains a $0$.
For $d=2$, these are the closed patterns of the previous sections. A box full of $1$s that is
maximal in this sense is also maximal for component-wise inclusion: if
$X_i\subsetneq X'_i$ for some $i$ and $X'_1\times\dots\times X'_d$ is full of $1$s, then any
$a\in X'_i\setminus X_i$ can be added to $X_i$. Hence closed boxes are exactly the $d$-adic
concepts of polyadic concept analysis~\cite{Wille95,Voutsadakis02}; see
also~\cite{BazinKN22}. For $d\ge3$, a concept is in general not determined by one of its
components, so we count concepts rather than closed sets.

Let $C_d$ be the number of closed boxes. For $x=(x_1,\dots,x_d)$ with $1\le x_i\le n_i$, write
$$V=\prod_{i=1}^dx_i,\qquad t_i=\frac{V}{x_i},\qquad
\kappa_d(x)=\prod_{i=1}^d\binom{n_i}{x_i}\;p^{V}\prod_{i=1}^d\left(1-p^{t_i}\right)^{n_i-x_i}.$$

\begin{proposition}\label{prop:ECd}
$\mathbb{E}(C_d)=\sum_{x}\kappa_d(x)+\delta_d$, where the sum runs over $1\le x_i\le n_i$ and
$\delta_d\in[0,d]$.
\end{proposition}

\begin{proof}
Fix $(X_1,\dots,X_d)$ with $|X_i|=x_i\ge1$. The box is full of $1$s with probability $p^V$.
For each $i$ and $a\in\mathcal{A}_i\setminus X_i$, the slice associated with $(i,a)$ has $t_i$
entries and contains a $0$ with probability $1-p^{t_i}$. The box and all these slices are
pairwise disjoint sets of entries: two slices of the same direction differ in position $i$,
and a slice of direction $i$ and a slice of direction $k\ne i$ are disjoint because the
first one has its $i$-th coordinate outside $X_i$ and the second one inside $X_i$. The
events are therefore independent, which gives $\kappa_d(x)$ after summing over the choices
of the $X_i$. If some $X_i$ is empty, the box is empty, so maximality forces
$X_k=\mathcal{A}_k$ for all $k\ne i$, and $X_i$ is then determined; this gives at most one
closed box for each $i$.
\end{proof}

\subsection{Two lemmas}

For integers $a,b\ge1$, $1\le x\le a$, $1\le y\le b$ and $q\in\,]0,1[$, let
$$\kappa_2(a,b,x,y;q)=\binom ax\binom by\,q^{xy}\left(1-q^y\right)^{a-x}\left(1-q^x\right)^{b-y},$$
so that $\kappa(n,m,x,y,p)=\kappa_2(n,m,x,y;p)$ in~\eqref{eq:EC}.

\begin{lemma}\label{lem:unif2}
For all $a,b,x,y,q$ as above, with $\lambda=\ln(1/q)$,
$$\ln\kappa_2(a,b,x,y;q)\le\frac{\ln a\,\ln b}{\lambda}.$$
\end{lemma}

\begin{proof}
Since $\binom ax q^{xy}(1-q^y)^{a-x}$ is a binomial probability, it is at most $1$, so
$\kappa_2\le\binom by\le b^y$; if $y\le\ln a/\lambda$, this gives the claim. The case
$x\le\ln b/\lambda$ is symmetric. Otherwise, $u=\ln a-y\lambda<0$ and $v=\ln b-x\lambda<0$, and,
bounding the last two factors by $1$ and using $\binom rk\le r^k$ and (F4),
$\ln\kappa_2\le x\ln a+y\ln b-xy\lambda=(\ln a\ln b-uv)/\lambda\le\ln a\ln b/\lambda$.
\end{proof}

\begin{lemma}\label{lem:pair}
For every $x$, every pair $a\ne b$ of directions, and $R=\prod_{i\ne a,b}x_i$,
$$\kappa_d(x)\le\prod_{i\ne a,b}\binom{n_i}{x_i}\;\kappa_2\!\left(n_a,n_b,x_a,x_b;\,p^{R}\right).$$
\end{lemma}

\begin{proof}
We have $p^V=(p^R)^{x_ax_b}$, $p^{t_a}=(p^R)^{x_b}$ and $p^{t_b}=(p^R)^{x_a}$; the maximality
factors of the directions $i\ne a,b$ are bounded by $1$.
\end{proof}

\subsection{Classification of the boxes}

We say that direction $i$ is \emph{active} if $x_i\ge2$, and we sort the terms of
Proposition~\ref{prop:ECd} according to the number of active directions.

\begin{proposition}\label{prop:three}
There is a constant $c_1$ such that, for $n$ large, every $x$ with at least three active
directions satisfies
$$\ln\kappa_d(x)\le\frac{\alpha_{(1)}\alpha_{(2)}N^2}{2L}+c_1N^{2-\frac{1}{d-1}}.$$
\end{proposition}

\begin{proof}
Let $a\ne b$ be two directions with $x_a\ge x_b\ge x_i$ for all $i\ne a,b$, and let
$R=\prod_{i\ne a,b}x_i$. Since at least three directions are active, the third largest
coordinate is at least $2$, so $R\ge2$; moreover, $R\le x_b^{d-2}$.

\emph{Case $x_bR\ge dAN/L$.} Using $\binom{n_i}{x_i}\le n_i^{x_i}$ and bounding all maximality
factors by $1$, $\ln\kappa_d(x)\le AN\sum_ix_i-LV\le AN\big(x_a+(d-1)x_b\big)-Lx_ax_bR
\le x_a\big(dAN-Lx_bR\big)\le0$.

\emph{Case $x_bR<dAN/L$.} Then $R^{(d-1)/(d-2)}\le x_bR<dAN/L$. A sum of integers $\ge2$ is at
most their product; hence the coordinates $x_i\ge2$ with $i\ne a,b$ have sum at most $R$, and
$\sum_{i\ne a,b}x_i\le d-2+R$. By Lemmas~\ref{lem:pair} and~\ref{lem:unif2},
$$\ln\kappa_d(x)\le AN\sum_{i\ne a,b}x_i+\frac{\ln n_a\ln n_b}{RL}
\le AN(d-2)+AN\left(\frac{dAN}{L}\right)^{\frac{d-2}{d-1}}+\frac{\alpha_{(1)}\alpha_{(2)}N^2}{2L}+O(N),$$
since $\ln n_a\ln n_b=\alpha_a\alpha_bN^2+O(N)$ and $R\ge2$; all the error terms are
$O(N^{2-1/(d-1)})$.
\end{proof}

\begin{proposition}\label{prop:few}
The sum of $\kappa_d(x)$ over the $x$ with at most one active direction is at most
$(d+1)\prod_in_i$.
\end{proposition}

\begin{proof}
If $x_i=1$ for all $i\ne j$, then $t_j=1$ and
$\kappa_d(x)\le\prod_{i\ne j}n_i\cdot\binom{n_j}{x_j}p^{x_j}(1-p)^{n_j-x_j}$; summing this
binomial probability over $x_j\ge2$ gives at most $\prod_{i\ne j}n_i$. The vector
$x=(1,\dots,1)$ contributes at most $\prod_in_i$.
\end{proof}

The boxes with exactly two active directions $j<k$ have $d-2$ singleton components. For such
$x$, $\binom{n_i}{1}=n_i$, $t_i=x_jx_k$ for $i\ne j,k$, $t_j=x_k$ and $t_k=x_j$, so their total
contribution is
$$S_{jk}=\Big(\prod_{i\ne j,k}n_i\Big)\sum_{x_j,x_k\ge2}\kappa_2(n_j,n_k,x_j,x_k;p)
\prod_{i\ne j,k}\left(1-p^{x_jx_k}\right)^{n_i-1}.$$
We write $\mathbb{E}(C_2(n_j,n_k))$ for~\eqref{eq:EC} with $(n,m)=(n_j,n_k)$, i.e.\ the average
number of closed patterns of a matrix with $n_j$ attributes and $n_k$ transactions.

\begin{lemma}\label{lem:spike}
For every pair $j<k$, $S_{jk}=(1+o(1))\big(\prod_{i\ne j,k}n_i\big)\,\mathbb{E}(C_2(n_j,n_k))$.
\end{lemma}

\begin{proof}
The upper bound $S_{jk}\le(\prod_{i\ne j,k}n_i)\,\mathbb{E}(C_2(n_j,n_k))$ is clear. For the lower
bound, apply Corollary~\ref{cor:lhote} with $(n,m)=(n_j,n_k)$, which is allowed since
$\ln n_k=(\alpha_k/\alpha_j)\ln n_j+O(1)$: the sum of $\kappa_2(n_j,n_k,x_j,x_k;p)$ over $W_{\tau'}$ is
$(1-o(1))\,\mathbb{E}(C_2(n_j,n_k))$. On $W_{\tau'}$, $x_j\ge\frac{\alpha_kN}{2L}$ and
$x_k\ge\frac{\alpha_jN}{2L}$ for $n$ large, so $x_j,x_k\ge2$ and, by Bernoulli's inequality,
$\prod_{i\ne j,k}(1-p^{x_jx_k})^{n_i-1}\ge1-d\,n^{A}e^{-\alpha_j\alpha_kN^2/(4L)}=1-o(1)$,
uniformly on $W_{\tau'}$.
\end{proof}

\subsection{Main result}

\begin{theorem}\label{thm:dim}
With $d\ge3$, $p\in\,]0,1[$ and the $n_i$ as above (the implicit constants depend on $d$,
$p$ and the $\alpha_i$),
$$\mathbb{E}(C_d)=(1+o(1))\sum_{1\le j<k\le d}\Big(\prod_{i\ne j,k}n_i\Big)\,\mathbb{E}\big(C_2(n_j,n_k)\big).$$
Consequently,
$$\ln\mathbb{E}(C_d)=\max_{j<k}\Big(\sum_{i\ne j,k}\ln n_i+\ln\mathbb{E}\big(C_2(n_j,n_k)\big)\Big)+O(1)
=\frac{\alpha_{(1)}\alpha_{(2)}}{L}(\ln n)^2+O(\ln n\,\ln\ln n).$$
\end{theorem}

\begin{proof}
Let $\Sigma_*$ denote the sum on the right-hand side. By Theorem~\ref{thm:main} applied to a
pair $\{j,k\}$ with $\alpha_j\alpha_k=\alpha_{(1)}\alpha_{(2)}$,
$\ln\Sigma_*\ge\alpha_{(1)}\alpha_{(2)}N^2/L-O(N\ln N)$. By Proposition~\ref{prop:ECd},
$\mathbb{E}(C_d)$ is the sum of $\delta_d$, of the contribution of the $x$ with at most one
active direction, of $\sum_{j<k}S_{jk}$, and of the contribution of the $x$ with at least three
active directions. The first two are $O(n^{\sum_i\alpha_i})$ by Proposition~\ref{prop:few}. Since
there are at most $\prod_in_i$ vectors $x$, Proposition~\ref{prop:three} bounds the last one by
$\exp\big(\alpha_{(1)}\alpha_{(2)}N^2/(2L)+O(N^{2-1/(d-1)})\big)$. These three quantities are
$o(\Sigma_*)$, and $\sum_{j<k}S_{jk}=(1+o(1))\Sigma_*$ by Lemma~\ref{lem:spike}. This proves the
first claim. The second follows since $\Sigma_*$ is a sum of $\binom d2$ terms, each of logarithm
$\sum_{i\ne j,k}\alpha_iN+\alpha_j\alpha_kN^2/L+O(N\ln N)$ by Theorem~\ref{thm:main}.
\end{proof}

\begin{corollary}\label{cor:dimsym}
If $n_1=\dots=n_d=n$, then $\mathbb{E}(C_d)\sim\binom d2\,n^{d-2}\,\mathbb{E}(C_2(n,n))$ and, with
the notation of Section~\ref{sec:second} for $m=n$,
$$\ln\mathbb{E}(C_d)=(d-2)\ln n+\ln\binom d2+G_0+\Sigma+O(\ln\ln n).$$
\end{corollary}

\begin{proof}
This is Theorem~\ref{thm:dim} with all terms equal, combined with Theorem~\ref{thm:second}.
\end{proof}

The proof also locates the closed boxes. Let $\mathcal{P}$ be the set of pairs $\{j,k\}$ with
$\alpha_j\alpha_k=\alpha_{(1)}\alpha_{(2)}$.

\begin{corollary}\label{cor:dimloc}
On average, almost all closed boxes have exactly $d-2$ singleton components, the two other
components being indexed by a pair $\{j,k\}\in\mathcal{P}$ and having sizes
$$x_j=\log n_k-\log\log\log n_k+O(1),\qquad x_k=\log n_j-\log\log\log n_j+O(1).$$
More precisely, the expected number of closed boxes that are not of this form is
$o(\mathbb{E}(C_d))$.
\end{corollary}

\begin{proof}
By the proof of Theorem~\ref{thm:dim}, all contributions other than the $S_{jk}$ are
$o(\mathbb{E}(C_d))$. If $\{j,k\}\notin\mathcal{P}$, then $\alpha_j\alpha_k\le\alpha_{(1)}\alpha_{(2)}-c$
for some constant $c>0$, so $S_{jk}\le\exp\big((\alpha_{(1)}\alpha_{(2)}-c)N^2/L+O(N\ln N)\big)
=o(\mathbb{E}(C_d))$. If $\{j,k\}\in\mathcal{P}$, the part of $S_{jk}$ coming from
$(x_j,x_k)\notin W_{\tau'}$ is at most $(\prod_{i\ne j,k}n_i)\,o(\mathbb{E}(C_2(n_j,n_k)))$ by
Corollary~\ref{cor:lhote}, which is $o(\mathbb{E}(C_d))$ by Theorem~\ref{thm:dim}.
\end{proof}

Thus a typical closed box of a random $d$-dimensional tensor is a closed pattern of a
two-dimensional slice that cannot be extended in the $d-2$ remaining directions, and the conjecture
of~\cite{LhoteRS05}, in the form of Corollary~\ref{cor:lhote}, holds for the two active components.
In dimension $2$ there is no frozen component, which is why this dimension reduction is not
visible there.

\subsection{Concentration in higher dimensions}

For $\{j,k\}\in\mathcal{P}$, let $W^{(j,k)}$ denote the set $W_{\tau'}$ of Section~\ref{sec:second}
for $(n,m)=(n_j,n_k)$, with $\tau'$ given by Corollary~\ref{cor:lhote}. Let $\mathcal{W}_d$ be the
set of size vectors $x$ with exactly two active directions $\{j,k\}\in\mathcal{P}$ and
$(x_j,x_k)\in W^{(j,k)}$, and let $C_{d,W}$ be the number of closed boxes with size vector in
$\mathcal{W}_d$. By Corollary~\ref{cor:dimloc}, $\mathbb{E}(C_{d,W})=(1-o(1))\,\mathbb{E}(C_d)$.
Let $\alpha_{\min}=\min_i\alpha_i$.

\begin{theorem}\label{thm:concd}
With $d\ge3$, $p\in\,]0,1[$ and the $n_i$ as above, there is a constant $c_3$ such that
$$\frac{\mathrm{Var}(C_{d,W})}{\mathbb{E}(C_{d,W})^2}=O\big((\ln n)^{c_3}\,n^{-\alpha_{\min}}\big).$$
Consequently, $C_d/\mathbb{E}(C_d)\to1$ in $L^1$ and in probability, and $C_{d,W}/C_d\to1$ in
probability: with probability $1-o(1)$, a proportion $1-o(1)$ of the closed boxes have the form
described in Corollary~\ref{cor:dimloc}.
\end{theorem}

\begin{proof}
For a box $P=(P_1,\dots,P_d)$ with size vector $x$, let $\Pi(P)=P_1\times\dots\times P_d$, so that
$|\Pi(P)|=V$, and let $\mu(P)=\prod_i(1-p^{t_i})^{n_i-x_i}$; the box $P$ is closed with probability
$\theta(P)=p^{V}\mu(P)$. We say that $P$ is \emph{typical} if $x\in\mathcal{W}_d$.

\emph{Preliminary estimates.} Let $P$ be typical, with active directions $\{j,k\}$. Then
$\mu(P)$ is the product of the two-dimensional factor $\mu(x_j,x_k)$ of the proof of
Theorem~\ref{thm:conc}, for $(n,m)=(n_j,n_k)$, and of the factors
$(1-p^{x_jx_k})^{n_i-1}=1-o(1)$, $i\ne j,k$ (see the proof of Lemma~\ref{lem:spike}). Hence
$1/\mu(P)\le(\ln n)^{c_3/2}$ for a suitable $c_3$. All components of $P$ have size $O(\ln n)$.
Moreover, $p^{t_j}=p^{x_k}\le e^{\tau'}\beta/n_j$ with $\beta=O(\ln\ln n)$ by definition of
$W^{(j,k)}$, similarly for $t_k$, and $p^{t_i}=p^{x_jx_k}\le n^{-2A}$ for $i\ne j,k$, as
$x_jx_k\asymp N^2$. Thus $p^{t_i(P)}=O(\ln\ln n/n_i)$ for every $i$.

We write $\mathbb{E}(C_{d,W}^2)=\sum\mathbb{P}(P\text{ and }P'\text{ are closed})$, over ordered
pairs of typical boxes, including $P=P'$. For such a pair, let
$\mathcal{D}=\{i : P_i\cap P'_i=\emptyset\}$. Note that $\Pi(P)\cap\Pi(P')\ne\emptyset$ if and only
if $\mathcal{D}=\emptyset$.

\emph{Separated pairs: $|\mathcal{D}|\ge2$.} The closedness of $P$ is the intersection of the event
``$\Pi(P)$ is full of $1$s'' and of the events $E_{i,a}(P)$: ``the slice $S_{i,a}(P)$ contains a
$0$'', for $i\in\{1,\dots,d\}$ and $a\in\mathcal{A}_i\setminus P_i$, where $S_{i,a}(P)$ is
$\Pi(P)$ with its $i$-th component replaced by $\{a\}$. The same holds for $P'$. The union of
$\Pi(P')$ and of all the slices of $P'$ is
$U'=\{c : c_k\in P'_k\text{ for all but at most one }k\}$. A cell of $S_{i,a}(P)$ has $c_k\in P_k$,
hence $c_k\notin P'_k$, for every $k\in\mathcal{D}\setminus\{i\}$. Therefore, $S_{i,a}(P)$ does
not meet $U'$ unless $|\mathcal{D}\setminus\{i\}|\le1$; since $|\mathcal{D}|\ge2$, this requires
$|\mathcal{D}|=2$, $i\in\mathcal{D}$ and $a\in P'_i$. So at most $\sum_{i\in\mathcal{D}}|P'_i|=O(\ln n)$
slices of $P$ meet $U'$, and they only exist if $|\mathcal{D}|=2$; symmetrically for $P'$. Let us
discard the events $E_{i,a}(P)$ whose slice meets $U'$, and the events $E_{i,a}(P')$ whose slice
meets the corresponding set $U=\Pi(P)\cup\bigcup_{i,a}S_{i,a}(P)$. We claim that the remaining
events, together with ``$\Pi(P)$ full'' and ``$\Pi(P')$ full'', concern pairwise disjoint sets of
entries. Indeed:
\begin{itemize}
\item the sets $\Pi(P)$ and $S_{i,a}(P)$ are pairwise disjoint, as in the proof of
Proposition~\ref{prop:ECd}, and similarly for $P'$;
\item $\Pi(P)\cap\Pi(P')=\emptyset$, since $\mathcal{D}\ne\emptyset$;
\item a retained slice of $P$ does not meet $U'$, which contains $\Pi(P')$ and all the slices of
$P'$; symmetrically, a retained slice of $P'$ does not meet $U\supseteq\Pi(P)$.
\end{itemize}
Since the entries are independent, events depending on pairwise disjoint sets of entries are
independent. Hence $\mathbb{P}(P,P'\text{ closed})$ is at most the product of the probabilities of
the retained events, whereas $\theta(P)\theta(P')$ is the product of the probabilities of all
events. Bounding the probability of the discarded events by $1$,
and using (F2),
$$\frac{\mathbb{P}(P,P'\text{ closed})}{\theta(P)\,\theta(P')}\le
\prod_{\text{discarded}}\big(1-p^{t}\big)^{-1}\le\exp\big(O(\ln n\,\ln\ln n\,n^{-\alpha_{\min}})\big)
=1+O\big(\ln n\,\ln\ln n\,n^{-\alpha_{\min}}\big).$$
Summing over these pairs gives at most $\big(1+O(\ln n\ln\ln n\,n^{-\alpha_{\min}})\big)\,
\mathbb{E}(C_{d,W})^2$.

\emph{Close pairs: $|\mathcal{D}|\le1$.} Dropping all maximality conditions,
$$\mathbb{P}(P,P'\text{ closed})\le p^{|\Pi(P)|+|\Pi(P')|-|\Pi(P)\cap\Pi(P')|}
\le(\ln n)^{c_3}\,\theta(P)\,\theta(P')\,p^{-|\Pi(P)\cap\Pi(P')|}.$$
Fix $P$, and fix a class $\mathcal{K}$ of typical boxes with given active pair
$\{j',k'\}\in\mathcal{P}$ and given sizes; all boxes of $\mathcal{K}$ have the same probability
$\theta_{\mathcal{K}}$ of being closed. Let $P'$ be uniform in $\mathcal{K}$: its components are
independent, each $P'_i$ being a uniform subset of $\mathcal{A}_i$ of the prescribed size. It
suffices to show that
$$\varepsilon_n=\max_{P,\mathcal{K}}\mathbb{E}\Big[p^{-|\Pi(P)\cap\Pi(P')|}\,
\mathbf{1}_{|\mathcal{D}|\le1}\Big]=O\big((\ln n)^4\,n^{-2\alpha_{\min}}\big),$$
since the contribution of close pairs is then at most
$$(\ln n)^{c_3}\varepsilon_n\sum_P\theta(P)\sum_{\mathcal{K}}|\mathcal{K}|\,\theta_{\mathcal{K}}
=(\ln n)^{c_3}\varepsilon_n\,\mathbb{E}(C_{d,W})^2.$$

For every $i$, $\mathbb{P}(P_i\cap P'_i\ne\emptyset)\le|P_i||P'_i|/n_i\le r$, with
$r=c(\ln n)^2n^{-\alpha_{\min}}$ for a suitable constant $c$: if both components are singletons,
this probability is $1/n_i$; if exactly one of them is a singleton, it is the probability that this
singleton lies in the other component; if both are active, it follows from a union bound. More
precisely, $\mathbb{P}(|P_i\cap P'_i|=o)\le(|P_i||P'_i|/n_i)^o$ by a union bound. If
$|\mathcal{D}|=1$, then $\Pi(P)\cap\Pi(P')=\emptyset$ and at least $d-1\ge2$ coordinates intersect,
which has probability at most $d\,r^2$. If $\mathcal{D}=\emptyset$, let $\mathcal{J}$ be the set of
directions that are active in both $P$ and $P'$; the other components intersect in at most one
element, so $|\Pi(P)\cap\Pi(P')|\le\prod_{i\in\mathcal{J}}|P_i\cap P'_i|$.
\begin{itemize}
\item If $|\mathcal{J}|\le1$, the active pairs $\{j,k\}$ and $\{j',k'\}$ share at most one
direction ($\mathcal{J}=\emptyset$ is possible only if $d\ge4$). All $d$ components must intersect,
and the expectation is at most
$r^{d-1}\sum_{o\ge1}\big(c(\ln n)^2/(p\,n^{\alpha_{\min}})\big)^o\le r^{d-1}$ for $n$ large (or
$p^{-1}r^d$ if $\mathcal{J}=\emptyset$).
\item If $|\mathcal{J}|=2$, then $\mathcal{J}=\{j,k\}=\{j',k'\}$, the $d-2\ge1$ frozen components
must coincide, which has probability $\prod_{i\ne j,k}n_i^{-1}=O(n^{-\alpha_{\min}})$. Let
$a=|P_j\cap P'_j|$ and $b=|P_k\cap P'_k|$. We repeat the computation of the proof of
Theorem~\ref{thm:conc} with $(n,m)=(n_j,n_k)$: writing $x_0,y_0$ for the corresponding quantities
($x_0=\log n_k$, $y_0=\log n_j$), we have
$\mathbb{P}(a,b)\le\big(x_0^2/n_j\big)^a\big(y_0^2/n_k\big)^b$, and, since both sizes lie in
$W^{(j,k)}$, $a<x_0$ and $b<y_0$, so that
$abL-a\ln n_j-b\ln n_k=L(x_0-a)(y_0-b)-\ln n_j\ln n_k/L\le-\frac12(a\ln n_j+b\ln n_k)$. Hence
$$\mathbb{E}\big[p^{-ab}\mathbf{1}_{a,b\ge1}\big]\le\sum_{a,b\ge1}\Big(\frac{x_0^2}{\sqrt{n_j}}\Big)^a
\Big(\frac{y_0^2}{\sqrt{n_k}}\Big)^b=O\Big(\frac{(\ln n)^4}{\sqrt{n_jn_k}}\Big)
=O\big((\ln n)^4\,n^{-\alpha_{\min}}\big).$$
\end{itemize}
In all cases, the bound is $O((\ln n)^4n^{-2\alpha_{\min}})$, which proves the claim on
$\varepsilon_n$ and the bound on $\mathrm{Var}(C_{d,W})$, after enlarging $c_3$.

The consequences follow as in the proof of Theorem~\ref{thm:conc}, with $C_d'=C_d-C_{d,W}$ and
$\mathbb{E}(C_d')=o(\mathbb{E}(C_d))$ by Corollary~\ref{cor:dimloc}.
\end{proof}

\begin{remark}
The case $d=2$ of this argument is the proof of Theorem~\ref{thm:conc}: there,
$|\mathcal{D}|=2$ corresponds to $X\cap X'=Y\cap Y'=\emptyset$. For $d\ge3$, the rate is better
because two typical boxes can only overlap if at least $d-1\ge2$ of their components intersect,
whereas each frozen component is a uniform singleton.
\end{remark}

\subsection{A hierarchy of scales}

The other configurations form a hierarchy of scales. For $S\subseteq\{1,\dots,d\}$ with
$k=|S|\ge2$ and a fixed $\rho\ge1$, let
$$\mathcal{B}_{S,\rho}=\Big\{x : x_i=1\text{ for }i\notin S,\ \max_{i\in S}x_i\le\rho\min_{i\in S}x_i\Big\},$$
the boxes with $k$ active components of comparable sizes, and let
$A_S=\max_{i\in S}\alpha_i$ and $\sigma_S=\sum_{i\in S}\alpha_i-A_S>0$. The case $S=\{1,\dots,d\}$
corresponds to ``interior'' boxes.

\begin{proposition}\label{prop:interior}
As $n\to\infty$,
$$\sigma_S\left(\frac{A_S}{L}\right)^{\frac1{k-1}}N^{\frac k{k-1}}\big(1-o(1)\big)
\;\le\;\ln\sum_{x\in\mathcal{B}_{S,\rho}}\kappa_d(x)\;\le\;
kA\rho\left(\frac{kA}{L}\right)^{\frac1{k-1}}N^{\frac k{k-1}}+2dAN .$$
In particular, $\ln\sum_{x\in\mathcal{B}_{S,\rho}}\kappa_d(x)=\Theta\big(N^{k/(k-1)}\big)$; for
$k=d$, the interior boxes contribute $\exp\big(\Theta(N^{d/(d-1)})\big)$.
\end{proposition}

\begin{proof}
\emph{Upper bound.} Let $x\in\mathcal{B}_{S,\rho}$, $\underline{x}=\min_{i\in S}x_i$ and
$\overline{x}=\max_{i\in S}x_i\le\rho\,\underline{x}$. Then
$V=\prod_{i\in S}x_i\ge\underline{x}^{k-1}\overline{x}$, and, bounding the maximality factors by
$1$ and using $\binom{n_i}{x_i}\le n_i^{x_i}$,
$$\ln\kappa_d(x)\le(d-k)AN+AN\sum_{i\in S}x_i-LV\le dAN+\overline{x}\big(kAN-L\underline{x}^{k-1}\big).$$
If $L\underline{x}^{k-1}\ge kAN$, this is at most $dAN$. Otherwise,
$\overline{x}\le\rho\,\underline{x}<\rho(kAN/L)^{1/(k-1)}$, and
$\ln\kappa_d(x)\le dAN+kA\rho(kA/L)^{1/(k-1)}N^{k/(k-1)}$. Since there are at most
$\prod_in_i\le e^{dAN}$ vectors $x$, the upper bound follows.

\emph{Lower bound.} Let $y=(A_SN/L)^{1/(k-1)}$, $s=\lceil y\rceil$, and let $x$ be given by
$x_i=s$ for $i\in S$ and $x_i=1$ otherwise; then $x\in\mathcal{B}_{S,1}\subseteq\mathcal{B}_{S,\rho}$
and $s\le n_i$ for $n$ large. By (F1), $\ln\binom{n_i}{s}\ge s(\alpha_iN-\ln s)-O(s)$ for $i\in S$, and
$\binom{n_i}{1}\ge1$ otherwise. Next, $V=s^k$ and
$s^{k-1}\le(y+1)^{k-1}\le y^{k-1}+(k-1)(y+1)^{k-2}$, so $LV\le s\big(A_SN+O(N^{(k-2)/(k-1)})\big)$.
For $i\in S$, $t_i=s^{k-1}\ge A_SN/L$, hence $n_ip^{t_i}=O(1)$ and, for $n$ large,
$p^{t_i}\le1/2$, so that (F2) gives $(1-p^{t_i})^{n_i-s}\ge e^{-O(1)}$. For $i\notin S$, $t_i=s^k\ge sA_SN/L$, hence
$(1-p^{t_i})^{n_i-1}\ge1-n^{A-sA_S}\ge1/2$ for $n$ large. Altogether,
$$\ln\kappa_d(x)\ge s\Big(N\sum_{i\in S}\alpha_i-k\ln s-A_SN-O\big(N^{\frac{k-2}{k-1}}\big)\Big)-O(1)
=s\,\sigma_SN\big(1-o(1)\big),$$
since $\ln s=O(\ln N)$. As $s\ge y$, this is the lower bound.
\end{proof}

\begin{remark}
The scales $N^{k/(k-1)}$ decrease from $N^2$ for $k=2$ to $N^{d/(d-1)}$ for $k=d$, which explains
why boxes with exactly two active components dominate. In the symmetric case $\alpha_i=1$, the
constant is exact on the diagonal. Let $s_*=(N/L)^{1/(k-1)}$ and let $D_S$ be the set of $x$ with
$x_i=s$ for $i\in S$ and $x_i=1$ otherwise, for some integer $s\ge1$. Then
$$\ln\sum_{x\in D_S}\kappa_d(x)=(k-1)L^{-\frac1{k-1}}N^{\frac k{k-1}}+O\big(N+s_*\ln s_*\big).$$
The lower bound is the computation above, with $\sigma_S=k-1$ and $s\le s_*+1$. For the upper
bound, fix $s$ and write $f(s)=kNs-Ls^k$, which is concave with maximum $(k-1)Ns_*$ at $s=s_*$.
Then $\ln\kappa_d\le(d-k)N+f(s)+k(n-s)\ln(1-p^{s^{k-1}})$. If $s\ge s_*$, we use
$f(s)\le(k-1)Ns_*$. If $s<s_*$, let $u=N-Ls^{k-1}>0$; then $(n-s)\ln(1-p^{s^{k-1}})\le-e^u/2$
and $f(s)=(k-1)Ns+su$, so that
$\ln\kappa_d\le(d-k)N+(k-1)Ns_*+\sup_u\big(su-\tfrac k2e^u\big)\le(d-k)N+(k-1)Ns_*+s\ln(2s)$.
There are at most $n$ values of $s$. For $k=2$, the error term $O(N\ln N)$ is consistent with
Theorem~\ref{thm:main}.
\end{remark}

\begin{remark}
The same argument quantifies the competing configurations. Let $C_d^{\ge\gamma}$ count the closed
boxes whose components all have size at least $\gamma$, for a fixed integer $\gamma\ge2$. In the
proof of Proposition~\ref{prop:three}, one now has $R\ge\gamma^{d-2}$, which gives
$\ln\mathbb{E}(C_d^{\ge\gamma})\le\alpha_{(1)}\alpha_{(2)}N^2/(\gamma^{d-2}L)+O(N^{2-1/(d-1)})$.
Conversely, choosing $d-2$ components of size $\gamma$ and applying Proposition~\ref{prop:lower}
with $p$ replaced by $p^{\gamma^{d-2}}$ shows that this bound is attained up to $O(N\ln N)$. Hence
the dominant boxes still have two active components, the other ones having the smallest
allowed size. By contrast, by Proposition~\ref{prop:interior} with $S=\{1,\dots,d\}$, boxes
whose components are all of the same order only contribute $\exp(\Theta(N^{d/(d-1)}))$, which is
much smaller.
\end{remark}

\begin{remark}
For $p=1/2$, $d=3$ and $n_1=n_2=n_3=10^4$, an exact evaluation of Proposition~\ref{prop:ECd}
gives $\ln\mathbb{E}(C_3)=88.58$, while $\ln\big(3n\,\mathbb{E}(C_2(n,n))\big)=88.58$. The
contributions of the boxes with at least three, respectively at most one, active directions have
logarithms $63.7$ and $19.5$. The largest term with three active directions is reached at
$x=(2,6,7)$ (up to permutation), in agreement with the previous remark.
\end{remark}

\section{Conclusion and perspectives}\label{sec:conclusion}

We have studied the expected number of closed sets in an $m\times n$ Bernoulli database, with
$p\in\,]0,1[$ and $\alpha>0$ fixed and $\ln m=\alpha\ln n+O(1)$. Starting from the exact
expression~\eqref{eq:EC}, which was already known~\cite{EmilionL09} (see
also~\cite[Proposition~4.1]{Sakurai21} for a related model), we proved that
\[
\ln\mathbb{E}(C)=\frac{1}{L}\bigl(\ln n\,\ln m-\ln m\,\ln\ln m-\ln n\,\ln\ln n\bigr)+O(\ln n),
\]
so that the expected number of closed sets is quasi-polynomial in this regime
(Theorem~\ref{thm:main}). This refines the superpolynomial lower bound obtained by
Sakurai~\cite{Sakurai21} in a related model (for general $0<p,q<1$ in the published version),
by determining the logarithmic order in the model considered here. Theorem~\ref{thm:second}
refines this estimate into
an expansion of $\ln\mathbb{E}(C)$ up to an additive $O(\ln\ln n)$, with two explicit additional
terms, and Theorem~\ref{thm:precise} determines $\mathbb{E}(C)$ up to a factor $1+o(1)$ as an explicit
sum over a bounded number of lattice points. The lattice structure has a further consequence:
the remainder of Theorem~\ref{thm:second} does not admit a deterministic coefficient at the scale
$\ln\ln n$. In the square case $m=n$, with $r(n)=\ln\mathbb{E}(C)-G_0-\Sigma$,
Corollary~\ref{cor:osc} gives
\[
\frac{r(n)}{\ln\ln n}=-1-\frac{2}{L}\,\delta_L(\xi_n)+o(1),
\]
where the fractional parts of $\xi_n$ are dense in $[0,1]$, so that the set of limit points of
$r(n)/\ln\ln n$ is the whole interval $\big[-1-\frac{2c_L}{L},-1\big]$. In particular, there is no
constant $c$ such that $r(n)=c\ln\ln n+o(\ln\ln n)$: the lattice correction is not a bounded
lower-order fluctuation, but a genuine oscillation at the scale $\ln\ln n$.

For the Gamma interpolation $F$ of $\ln\kappa$, the logarithm of the expected number of closed sets
with given size and support, Theorem~\ref{thm:global} and Lemma~\ref{lem:max} show that the global maximizer is unique
and satisfies
\[
x^\sharp=\log m-\log\log\log m+\varepsilon_1,\qquad y^\sharp=\log n-\log\log\log n+\varepsilon_2,
\]
with
\[
\varepsilon_1\sim\frac{\log\log\log n}{\ln\log m},\qquad\varepsilon_2\sim\frac{\log\log\log m}{\ln\log n}.
\]
It thus lies below the first-order location $(\log m,\log n)$, and the corrections
$\varepsilon_1,\varepsilon_2>0$ tend to zero very slowly. Over integer sizes,
Corollary~\ref{cor:discrete} places the maximizer at distance $O(1)$ from $(x^\sharp,y^\sharp)$.
More importantly for applications, Corollary~\ref{cor:lhote} shows that, on average, almost all
closed patterns, and almost all $\gamma$-closed patterns for a fixed threshold $\gamma$, have a size
and a support at bounded distance from $\log m-\log\log\log m$ and $\log n-\log\log\log n$. This
solves the first open problem of~\cite[Section~5]{LhoteRS05} in this precise form, and
Theorem~\ref{thm:conc} shows that it also holds, in probability, for a typical database.

In dimension $d\ge3$, Theorem~\ref{thm:dim} and Corollary~\ref{cor:dimloc} show that the
expected number of closed boxes reduces to two-dimensional quantities: almost all closed boxes
have exactly two active components, the $d-2$ other ones being singletons. Boxes with more active
components contribute on smaller scales, $\exp(\Theta(N^{k/(k-1)}))$ for $k$ comparable active
components (Proposition~\ref{prop:interior}). As in dimension $2$, the number of closed boxes
is concentrated around its mean (Theorem~\ref{thm:concd}), so that these statements also hold for a
typical tensor.

\paragraph{Open questions.}
Theorem~\ref{thm:precise} reduces the question of whether the integer maximizer of $\kappa$ is one
of the integer neighbours of $(x^\sharp,y^\sharp)$ to the maximization of the explicit concave
function $\Phi$ over a lattice, up to near-ties; we have not settled it.

Theorem~\ref{thm:conc} shows that $C$ is concentrated around its mean, by a second-moment
argument restricted to the patterns of typical sizes. Whether $\mathrm{Var}(C)=o(\mathbb{E}(C)^2)$
holds for the full count, and what the order of the fluctuations of $C$ is, remain open; the former
would require a control of the joint maximality conditions of overlapping atypical patterns; the
same question arises for $C_d$, whose concentration is given by Theorem~\ref{thm:concd}. In higher
dimensions, imposing a minimal
size $\gamma_n\to\infty$ on all components would eventually exclude the configurations with two
active components; for $\gamma_n$ of order $(\log n)^{1/(d-1)}$, the interior configurations would
become relevant, and their precise location would play the role of Theorem~\ref{thm:global}.
Finally, our asymptotic statements hold for $n$ larger than a threshold that the proofs do not make
explicit, and that can be very large when $p$ is small.

These estimates also suggest a possible starting point for studying the average size of the
Duquenne--Guigues basis, whose premises are the pseudo-intents of a formal context. Kahn and
Bazin~\cite{KahnB18} showed, using results of~\cite{DavidLMR15} on minimal transversals of random
hypergraphs, that the base of proper premises has quasi-polynomial size on average. The
Duquenne--Guigues basis seems harder to handle: counting pseudo-intents is
$\sharp P$-hard~\cite{Kuznetsov04}; Kuznetsov and Obiedkov~\cite{Kuznetsov2006} proved that
deciding whether an attribute set is a pseudo-intent is in coNP, and that counting pseudo-intents
is polynomially Turing-equivalent to a $\sharp P$-complete problem; Babin and
Kuznetsov~\cite{Babin10} showed that this decision problem is in fact coNP-complete. These results
suggest that the average-case study of pseudo-intents is substantially more challenging.

\section*{Acknowledgements}
The author thanks Julien David and Alexandre Bazin for suggesting this topic and for helpful
informal discussions. The author also thanks Taro Sakurai for bringing the published version
of~\cite{Sakurai21} to his attention and for clarifying its scope. This work was supported by
the French National Research Agency (ANR) under Grant ANR-23-CE48-0014 (project PAnDAG).

\end{document}